\documentclass[a4paper,reqno,12pt]{amsart}

\usepackage[T1]{fontenc}
\usepackage{iftex}
\ifPDFTeX
    \usepackage[utf8]{inputenc}
\fi
\usepackage[english]{babel} 
\usepackage{lmodern}
\usepackage{microtype}

\usepackage[margin=1.1in]{geometry}

\usepackage{amsmath}
\usepackage{amsthm}
\usepackage{amssymb}
\usepackage{amsfonts}
\usepackage{mathtools}
\usepackage{mathrsfs}
\usepackage{esint}
\usepackage{bm}
\usepackage{bbm}

\usepackage{graphicx}
\usepackage{booktabs}
\usepackage{caption}
\usepackage{subcaption}
\usepackage{enumitem}
\usepackage{quoting}
\quotingsetup{font=small}

\usepackage{tikz}
\usepackage{pgfplots}
\pgfplotsset{compat=1.18}
\usepgfplotslibrary{fillbetween}

\usepackage{orcidlink}

\usepackage{hyperref}
\usepackage{bookmark}

\hypersetup{
    colorlinks=true,
    linkcolor=blue,
    citecolor=blue,
    urlcolor=black,
    linktoc=all,
    hypertexnames=false
}

\theoremstyle{plain}
\newtheorem{lemma}{Lemma}[section]
\newtheorem{proposition}[lemma]{Proposition}
\newtheorem{theorem}[lemma]{Theorem}

\theoremstyle{definition}
\newtheorem{defi}[lemma]{Definition}
\newtheorem{remark}{Remark}[section]

\newcounter{proofstep}
\newcommand{\proofstep}[3]{%
    \par\medskip
    \noindent\refstepcounter{proofstep}%
    \begin{samepage}%
        {\bfseries\boldmath Step \theproofstep\ (#1).}%
        \label{#2}%
        \par\nobreak\smallskip\noindent
        \textit{#3}\par
    \end{samepage}
    \smallskip
}

\numberwithin{equation}{section}

\allowdisplaybreaks

\title[Nonlocal Dirichlet Problems with an Overdetermined Condition]
{Exterior Overdetermination for Nonlocal Dirichlet Problems on Rough Sets}

\author[Efe Akbayir]
{Efe Akbayir}

\address{
    Efe Akbayir.
    Mathematical Institute,
    Justus Liebig University Giessen,
    Arndtstraße 2,
    35392 Giessen,
    Germany
}

\email{efe.akbayir@uni-giessen.de}

\date{\today}



\begin{document}

\begin{abstract}
    We study Serrin-type symmetry for nonlocal torsion problems with
    radially nonincreasing kernels. Let \(u\) be the torsion solution
    in a bounded regular open set \(\Omega\subset\mathbb R^n\) with
    connected exterior \(\mathbb R^n\setminus\overline\Omega\).
    Suppose that \(K_t=\{d_\Omega\leq t\}\) contains the convex hull
    of \(\Omega\) for some \(t>0\). For a class of radial observation
    kernels \(\phi\) whose profiles have nonvanishing derivative on
    \([t,t+\operatorname{diam}(\Omega)]\), we prove that constancy of
    \(\phi\ast u\) on \(\partial K_t\) forces \(\Omega\) to be a ball.
    Without assuming any smoothness of \(\partial\Omega\), we first
    show that \(\partial K_t\) is of class \(C^{1,1}\) and coincides
    with the full distance level \(\{d_\Omega=t\}\). We deduce that
    \(\operatorname{reach}\overline\Omega\geq t\).
    For fractional torsion on star-shaped domains, constancy of
    the nonlocal normal derivative on a single distance level
    suffices for any \(t>0\).
    If \(\overline\Omega\) has positive reach, we also prove rigidity
    for data on the full outer normal image at arbitrary distances.
    The key geometric step in the moving-plane argument is to show
    that normals traced back from the observation surface cover
    the entire cap of a nearer distance level.
    For the fractional Laplacian we obtain quantitative stability
    on the normal image under additional regularity and separation
    assumptions.
\end{abstract}

\maketitle

\section{Introduction}
\label{sec:introduction}

Serrin's symmetry theorem \cite{Serrin1971} characterizes the ball
by the constancy of the normal derivative of the torsion function
on the boundary. For the fractional Laplacian, the nonlocal normal
derivative of Dipierro, Ros-Oton, and Valdinoci
\cite{dipierro2014nonlocalproblemsneumannboundary} is defined
throughout the exterior of the domain. We ask when its constancy
on a single exterior distance level forces the domain to be a ball.

Throughout the paper we assume \(n\geq2\) and \(\Omega\neq\emptyset\).
Let \(\Omega\subset\mathbb R^n\) be a bounded regular open set,
so that \(\Omega=\operatorname{int}\overline\Omega\).
For \(t>0\), write
\[
    d_\Omega(x):=\operatorname{dist}(x,\Omega),
    \qquad K_t:=\{d_\Omega\leq t\},
    \qquad \Gamma_t:=\{d_\Omega=t\}.
\]
For the fractional torsion problem, Gatti, Scheuer, and Weth
\cite[Theorem~1.1]{Gatti_2026} proved that constancy of the
nonlocal normal derivative on \(\Gamma_t\) forces \(\Omega\)
to be a ball whenever
\[
    0<t<r_\Omega:=\operatorname{reach}\overline\Omega.
\]
For convex domains this covers every \(t>0\). The bound on \(t\)
gives \(C^{1,1}\) regularity of \(\Gamma_t\) and ensures that
at the critical position for \(\{d_\Omega<t\}\) the reflected cap
of \(\Omega\) lies in \(\Omega\) \cite[Lemma~3.1]{Gatti_2026}.

In our main result, Theorem~\ref{thm::I-TorsionlinearFernFeld},
we derive a lower bound on the reach from the overdetermined
condition. Suppose that \(\mathbb R^n\setminus\overline\Omega\)
is connected and \(K_t\) contains the convex hull of \(\Omega\).
Then constancy of the nonlocal normal derivative on
\(\partial K_t\) alone forces \(\Omega\) to be a ball.
In general, \(\partial K_t\) can be a proper subset of \(\Gamma_t\).
Under these hypotheses we prove, prior to the symmetry argument, that
\[
    \partial K_t=\Gamma_t,
    \qquad
    \operatorname{reach}\overline\Omega\geq t.
\]
The convex hull condition holds for every
\(t\geq\operatorname{diam}(\Omega)\), even when \(r_\Omega=0\).

For star-shaped domains, constancy on \(\Gamma_t\) suffices for
any \(t>0\) (Theorem~\ref{thm:I-TorsionlinearStern}).

The far-field result holds for a wider class of nonlocal operators.
Let \(J\colon\mathbb R^n\setminus\{0\}\to[0,\infty)\) be a measurable
kernel of the form \(J(z)=\widetilde J(|z|)\). We assume that
\(\widetilde J\) is nonincreasing and that
\begin{equation}\tag{J1}\label{eq:J1}
    \int_{\mathbb{R}^n}\min\{1,|z|^2\}J(z)\,dz<\infty,
    \qquad
    \int_{\mathbb{R}^n}J(z)\,dz=\infty.
\end{equation}
We require strict monotonicity of \(\widetilde J\) only in the
semilinear setting. For \(u\in C_c^2(\Omega)\), the associated
operator is given by
\[
    [Iu](x)=\operatorname{P.V.}\int_{\mathbb R^n}
    (u(x)-u(y))J(x-y)\,dy,
    \qquad x\in\mathbb R^n.
\]
Let \(u\) be the weak solution of the torsion problem
\begin{equation}\label{eq:I-TorsionGl}
    \begin{cases}
        Iu=1 & \text{in }\Omega,\\
        u=0 & \text{in }\mathbb{R}^n\setminus\Omega.
    \end{cases}
\end{equation}
The overdetermined condition prescribes a constant value of
\(\phi\ast u\) on a given set. In the symmetry results the
observation kernel
\(\phi\in C^{1,1}_{\mathrm{loc}}(\mathbb R^n\setminus\{0\})\)
is radial, with \(\phi(z)=\widetilde\phi(|z|)\).
We allow either sign of \(\widetilde\phi'\), provided it does
not vanish on the interval specified in each theorem.
All prescribed convolution values are understood as finite
Lebesgue integrals.

For \(J(z)=c_{n,s}|z|^{-n-2s}\), \(0<s<1\), we have
\(I=(-\Delta)^s\). Since \(u\) vanishes outside \(\Omega\),
the choice \(\phi=-J\) gives
\[
    (\phi\ast u)(x)=\mathcal N_s u(x)
    =-c_{n,s}\int_\Omega\frac{u(y)}{|x-y|^{n+2s}}\,dy,
    \qquad x\in\mathbb R^n\setminus\overline\Omega.
\]

The moving-plane method goes back to Alexandrov's characterization
of spheres by constant mean curvature and to Serrin's symmetry
theorem. For quantitative versions of the latter see
\cite{10.57262/ade/1366030751}. Conditions on inner parallel
surfaces were studied in \cite{Ciraolo2016} for the Laplacian and
in \cite{ciraolo2022symmetryquantitativestabilityparallel} for the
fractional Laplacian. Fall and Jarohs
\cite{fall2025overdeterminedproblemsfractionallaplacian} studied
the fractional normal derivative on \(\partial\Omega\).

Our comparison of \(u\) with its reflection follows Gatti,
Scheuer, and Weth \cite{Gatti_2026}. In their proof the critical
contact occurs on the surface where the data are prescribed.
In Theorem~\ref{thm:I-TorsionLinear} we assume that
\(X:=\overline\Omega\) has positive reach. Keeping the observation
distance \(t\) fixed, we apply the moving-plane method to
\(\{d_\Omega<s\}\) for \(0<s<\min\{t,r_\Omega\}\).

Write \(\operatorname{nor}X\) for the unit normal bundle of \(X\)
and
\[
    \mathcal N_t(X):=N_t(\operatorname{nor}X)
    =\{x+t\nu\mid(x,\nu)\in\operatorname{nor}X\}
\]
for its outer normal image. If \(\partial\Omega\) is of class
\(C^{1,1}\) with outer unit normal \(\nu_\Omega\), then
\[
    \operatorname{nor}X
    =\{(x,\nu_\Omega(x))\mid x\in\partial\Omega\},
    \qquad
    \mathcal N_t(X)
    =\{x+t\nu_\Omega(x)\mid x\in\partial\Omega\}.
\]
We have
\[
    \Gamma_t=\mathcal N_t(X)\quad\text{for }0<t\leq r_\Omega,
    \qquad
    \Gamma_t\subsetneq\mathcal N_t(X)\quad\text{for }t>r_\Omega.
\]
Thus the bound \(r_\Omega\geq t\) recovered in the far-field
problem suffices to identify the two observation sets even at
\(t=r_\Omega\).

\begin{figure}[htbp]
    \centering
    \includegraphics[
        width=0.80\linewidth,
        height=0.40\textheight,
        keepaspectratio
    ]{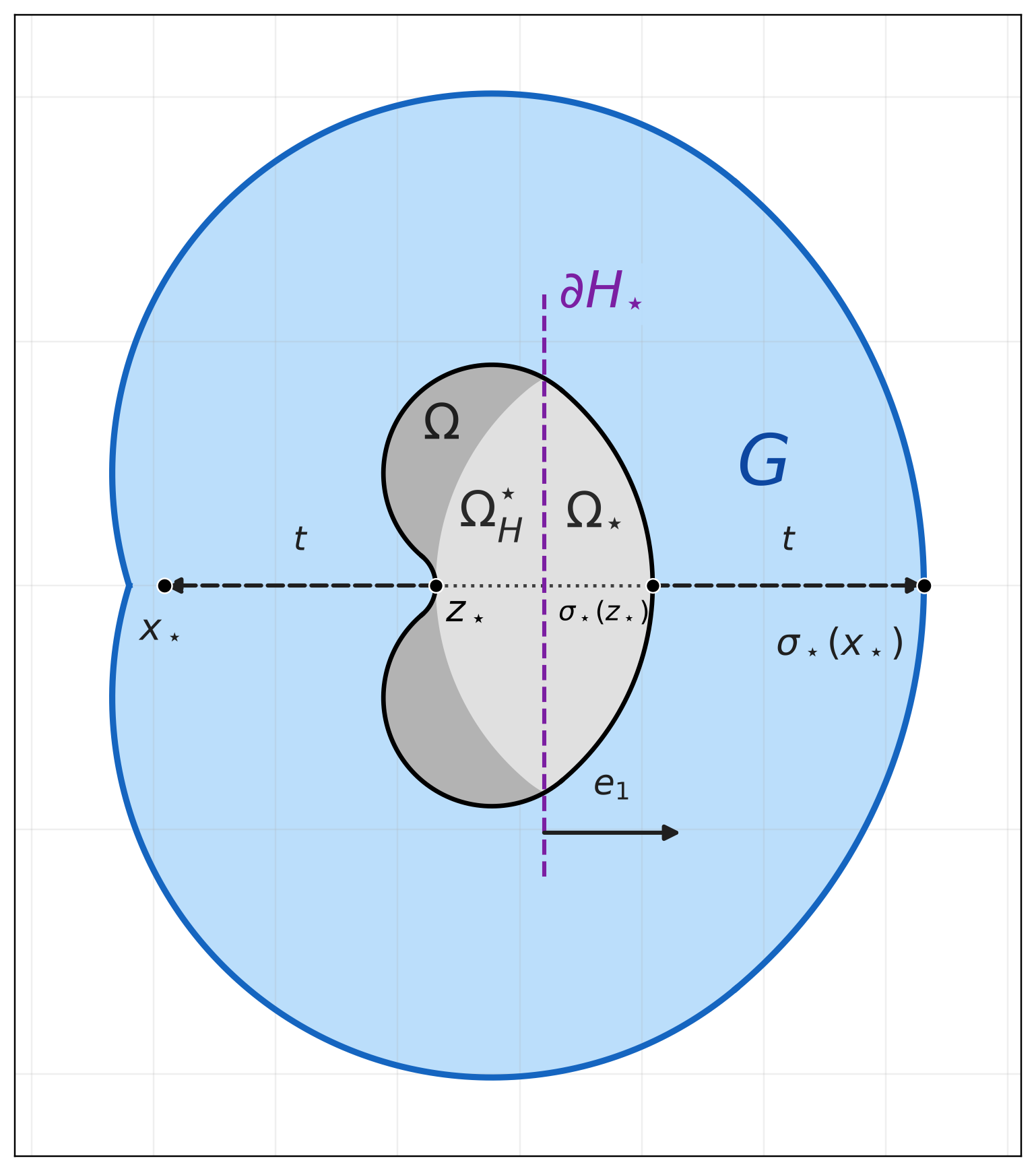}
    \caption{Interior touching beyond the reach. Here
        $G=\{d_\Omega<t\}$, $\Gamma_t=\partial G$, and
        $\partial H_\star$ is the critical hyperplane.
        If $d_\Omega(z_\star+tv)<t$, the condition on $\Gamma_t$
        prescribes no value at $z_\star+tv$.}
    \label{fig:normal-rays-beyond-reach}
\end{figure}

At an interior touching point on \(\Gamma_s\), following the two
corresponding normals gives a pair of reflected points in
\(\mathcal N_t(X)\). Beyond the reach, one of these points may
lie at distance less than \(t\) from \(\Omega\)
(Figure~\ref{fig:normal-rays-beyond-reach}). In this regime
Theorem~\ref{thm:I-TorsionLinear} requires additional data through
the condition
\begin{equation}\label{eq:Überbestimmung}
    \phi\ast u=c
    \qquad\text{on }\mathcal{N}_t(X).
\end{equation}

At a non-transversal intersection the moving direction is tangent
to \(\Gamma_s\). The outer normal map need not preserve this tangent
direction, even for a bounded \(C^{1,1}\) domain
(see Appendix~\ref{app:tangential-counterexample}). Thus
\eqref{eq:Überbestimmung} alone does not justify differentiating
along the moving direction.

In the absence of symmetry about the critical plane,
antisymmetric comparison gives a strict sign for the directional
derivative of \(\phi\ast u\) near the observed cap. This controls
the normals traced back from \(\partial K_t\) to \(\Gamma_s\).
The main step in Theorem~\ref{thm:Berglemma} is to prove that
these normals cover the entire cap of \(\Gamma_s\), including
its intersection with the critical plane.
\subsection{Main results}
For $X\subseteq\mathbb R^n$, write $d_X(y):=\operatorname{dist}(y,X)$
and let
\[
    \operatorname{Unp}_X=U_X
    :=
    \bigl\{
    y\in\mathbb{R}^n
    \mid
    \exists!\,x\in X\text{ such that }d_X(y)=|x-y|
    \bigr\}.
\]
We also write $B_\epsilon(X):=\{d_X<\epsilon\}$ for the
$\epsilon$-neighborhood of $X$.
For $y\in U_X$, the nearest-point projection onto $X$ is denoted by
\[
    \Pi_X(y):=\operatorname*{argmin}_{x\in X}|x-y|.
\]
For $x\in X$, set
\[
    \operatorname{reach}(X,x)
    :=
    \sup\{r\geq0\mid B_r(x)\subset U_X\},
    \qquad
    \operatorname{reach}X
    :=
    \inf_{x\in X}\operatorname{reach}(X,x).
\]
If $\operatorname{reach}X>0$, then $X$ is called a set of positive
reach. Such a set is necessarily closed.

Federer's characterization provides a direct description of the unit
normal bundle in terms of the metric projection.

\begin{defi}\label{defi:nor}
    Let $X\subset\mathbb{R}^n$ satisfy $\operatorname{reach}X>0$, and fix
    $\rho\in(0,\operatorname{reach}X)$. The unit normal bundle of $X$ is
    \[
        \operatorname{nor}X
        :=
        \bigl\{
        (x,\nu)\in\partial X\times\mathbb{S}^{n-1}
        \mid
        \Pi_X(x+\rho\nu)=x
        \bigr\}.
    \]
    By item~(12) of Theorem~4.8 in~\cite{6fe0bdee-acb9-3218-a361-f3d025305446}, this set is
    independent of the choice of $\rho$.
\end{defi}

For $t>0$, the outer normal map is
\[
    N_t\colon\operatorname{nor}X\to\mathbb{R}^n,
    \qquad
    N_t(x,\nu):=x+t\nu.
\]

\begin{theorem}\label{thm:I-TorsionLinear}
    Let $\Omega\subset\mathbb{R}^n$ be a bounded regular open set with
    $\operatorname{reach}\overline{\Omega}=r_\Omega>0$, and let $t>0$.
    Let $\phi\in C_{\mathrm{loc}}^{1,1}(\mathbb{R}^n\setminus\{0\})$ be
    radial with $\phi(z)=\widetilde{\phi}(|z|)$, and assume that
    \[
        \widetilde{\phi}'(\rho)\neq0
        \qquad\text{for every }
        \rho\in(0,\operatorname{diam}(\Omega)+t].
    \]
    If the solution $u\in\mathcal{D}(\Omega)$ of the $I$-torsion problem
    \eqref{eq:I-TorsionGl} satisfies
    \[
        \phi\ast u=c
        \qquad
        \text{on }\mathcal{N}_t(\overline{\Omega})
    \]
    for some $c\in\mathbb{R}$, then $\Omega$ is a ball.
\end{theorem}

In the far-field case, separation by a hyperplane gives
$\nabla(\phi\ast u)\neq0$ on $\partial K_t$. Constancy of
$\phi\ast u$ there yields $C^{1,1}$ regularity of $\partial K_t$.
Since the exterior is connected,
Lemma~\ref{lem:DistanzniveauParallelrand} gives
\[
    \overline\Omega
    =\{b\in\mathbb R^n:\overline B_t(b)\subseteq K_t\},
    \qquad \partial K_t=\Gamma_t.
\]
We then use a partial converse to the regularity of distance
levels below the reach (Lemma~\ref{lem:ReachAusDistanzniveau}).
If a nonempty closed set $X$ has connected complement and
$\{d_X=t\}$ is a nonempty embedded $C^1$ hypersurface without
boundary, then $\operatorname{reach}X\geq t$.

\begin{theorem}\label{thm::I-TorsionlinearFernFeld}
    Let $\Omega\subset\mathbb{R}^n$ be a nonempty bounded
    regular open set such that
    $\mathbb{R}^n\setminus\overline{\Omega}$ is connected.
    Let $t>0$ and set
    \[
        D:=\{d_\Omega<t\},
        \qquad
        K:=\overline D=\{d_\Omega\leq t\}.
    \]
    Assume that
    \[
        \overline{\operatorname{conv}(\Omega)}\subseteq K.
    \]

    Let $\phi\in C_{\mathrm{loc}}^{1,1}
    (\mathbb{R}^n\setminus\{0\})$ be radial, with
    $\phi(z)=\widetilde{\phi}(|z|)$, and assume that
    \[
        \widetilde{\phi}'(\rho)\neq0
        \qquad\text{for every }
        \rho\in[t,\operatorname{diam}(\Omega)+t].
    \]
    If the solution $u\in\mathcal{D}(\Omega)$ of the
    $I$-torsion problem \eqref{eq:I-TorsionGl} satisfies
    \[
        \phi\ast u=c
        \qquad\text{on }\partial K
    \]
    for some $c\in\mathbb{R}$, then $\Omega$ is a ball.
\end{theorem}

An annulus shows why the connectedness assumption is needed.
If $t$ exceeds the inner radius, then $K$ is a closed ball and
$\partial K=\Gamma_t$. By radial symmetry, $\phi\ast u$ is constant
on this sphere.

On a star-shaped domain, comparison with dilates of the fractional
torsion solution gives strict radial monotonicity of $\mathcal N_s u$
in the exterior. This supplies the nonvanishing gradient at every
distance $t>0$.

\begin{theorem}\label{thm:I-TorsionlinearStern}
Let $s\in(0,1)$ and let $\Omega\subset\mathbb R^n$ be a bounded
regular open domain containing the origin and star-shaped with
respect to it. Let $t>0$, and set
\[
    J(z):=c_{n,s}|z|^{-n-2s},
    \qquad
    \phi(z):=-c_{n,s}|z|^{-n-2s}.
\]
If the solution $u\in\mathcal D(\Omega)$ of the $I$-torsion problem
\eqref{eq:I-TorsionGl}, with $I=(-\Delta)^s$, satisfies
\[
    \phi\ast u=\mathcal{N}_s u=c
    \qquad
    \text{on }\{d_\Omega=t\}
\]
for some $c\in\mathbb R$, then $\Omega$ is a ball.
\end{theorem}

We now return to general kernels and introduce the notion of
a non-transversal reflection contact.

\begin{defi}\label{defi:movingPlanes}
Let $\Omega\subset\mathbb R^n$ be a nonempty bounded regular open set.
For $e\in\mathbb S^{n-1}$ and $\lambda\in\mathbb R$, set
\[
    H_\lambda:=\{x\in\mathbb R^n:x\cdot e>\lambda\},
    \qquad
    T_\lambda:=\partial H_\lambda,
\]
and define
\[
    \sigma_\lambda(x):=x-2((x\cdot e)-\lambda)e,
    \qquad
    H^\lambda:=\sigma_\lambda(H_\lambda).
\]
We further write
\[
    \Omega_\lambda:=\Omega\cap H_\lambda,
    \qquad
    \Omega^\lambda:=\sigma_\lambda(\Omega),
    \qquad
    \Omega_H^\lambda:=\sigma_\lambda(\Omega_\lambda)
    =\Omega^\lambda\cap H^\lambda,
\]
and $\Lambda(\Omega):=\sup\{x\cdot e:x\in\Omega\}$.
The critical height in the direction $e$ is
\[
    \lambda_\star
    :=\inf\bigl\{\lambda\in\mathbb R:
    \Omega_H^\mu\subseteq\Omega
    \text{ for every }\mu\in(\lambda,\Lambda(\Omega))\bigr\}.
\]
We call $T_{\lambda_\star}$ the \emph{critical hyperplane}.

For $t>0$, we say that $\Omega$ admits
\emph{a non-transversal reflection contact at distance $t$}
if, for some direction $e\in\mathbb S^{n-1}$, there exist
$p\in \overline{H_{\lambda_\star}}$ and $q\in\partial\Omega$ such that
\[
    d_\Omega(p)=|p-q|=t,
    \qquad
    (p-q)\cdot e=0.
\]
\end{defi}

We abbreviate the subscript or superscript $\lambda_\star$ to
$\star$. A single non-transversal reflection contact at distance
$t$ suffices for rigidity with data on $\partial K_t$.
In particular, a bounded regular open set that is Steiner symmetric
in one direction admits such a contact for every $t>0$.

\begin{theorem}\label{thm:I-TorsionLinearBerg}
Let $\Omega\subset\mathbb R^n$ be a nonempty bounded regular open
set, let $t>0$, and set $K_t:=\{d_\Omega\leq t\}$.
Assume that $\Omega$ admits
\emph{a non-transversal reflection contact at distance $t$}
in the sense of Definition~\ref{defi:movingPlanes}.

Let $\phi\in C_{\mathrm{loc}}^{1,1}(\mathbb R^n\setminus\{0\})$
be radial with $\phi(z)=\widetilde{\phi}(|z|)$, and assume that
\[
    \widetilde{\phi}'(\rho)\neq0
    \qquad\text{for every }
    \rho\in[t,\operatorname{diam}(\Omega)+t].
\]
If the solution $u\in\mathcal D(\Omega)$ of the $I$-torsion problem
\eqref{eq:I-TorsionGl} satisfies
\[
    \phi\ast u=c
    \qquad
    \text{on }\partial K_t
\]
for some $c\in\mathbb R$, then $\Omega$ is a ball.
\end{theorem}

The proofs use radiality and regularity of $\phi$ only in a radial
neighborhood of the nonzero difference vectors that occur in the
integrals. If their lengths lie in $[a,b]\subset(0,\infty)$, an open
annulus containing $\{z:a\leq|z|\leq b\}$ suffices.

The following geometric criterion requires no assumption on
the reach of $\overline\Omega$. The function $F$ need only be
defined in an arbitrarily thin neighborhood of $\Gamma_t$.
In our applications $F=\phi\ast u$.

\newpage

\begin{theorem}\label{thm:Berglemma}
Let $\Omega\subset\mathbb R^n$ be a nonempty bounded regular open set.
Use the moving-plane notation in the direction $e_1$,
and write $\pi_x(x_1,x'):=x'$.
Fix
\[
    t>0,
    \qquad s\in(0,t),
    \qquad \lambda\in[\lambda_\star,\Lambda(\Omega)+t),
\]
and set $r:=t-s>0$. Choose $a\in(0,r)$ and define
\[
    \begin{aligned}
        U&:=\{d_\Omega<s\},
        &D&:=\{d_\Omega=t\},\\
        K_t&:=\{d_\Omega\leq t\},
        &D_a&:=\{t-a<d_\Omega<t+a\}.
    \end{aligned}
\]
Suppose that $F\in C^{1,1}(D_a)$ satisfies
\[
    \partial_1F\ne0
    \qquad
    \text{on }\overline{H_\lambda}\cap D_a,
\]
and that $F=c$ on $\partial K_t$ for some $c\in\mathbb R$.

Then
\[
    D_\lambda:=D\cap\overline{H_\lambda}
    =\partial K_t\cap\overline{H_\lambda}.
\]
This set is the graph of a $C^{1,1}$ function over
$\pi_x(D_\lambda)$, with regularity up to $D\cap\partial H_\lambda$.
There exist a constant $c_0>0$ and a unit normal field $\eta$ on
$D_\lambda$ such that
\[
    \eta(z)\cdot e_1\ge c_0
    \qquad
    \text{for all }z\in D_\lambda,
\]
and the map
\[
    P_r:D_\lambda\to\partial U,
    \qquad z\longmapsto z-r\eta(z),
\]
is an embedding whose image contains
$\partial U\cap\overline{H_\lambda}$.

Moreover, $\partial U$ is a $C^{1,1}$ hypersurface in a neighborhood
of $\partial U\cap\overline{H_\lambda}$, and this cap is the graph of
a $C^{1,1}$ function over $\pi_x(\partial U\cap\overline{H_\lambda})$,
with regularity up to the plane.
On a relatively open neighborhood $\mathcal V$ of this cap in
$\partial U$, the outer unit normal field
$\nu\in C^{0,1}(\mathcal V;\mathbb S^{n-1})$ satisfies
\[
    \nu(p)\cdot e_1\ge c_0
    \qquad
    \text{for all }p\in\partial U\cap\overline{H_\lambda}.
\]
In particular, a \emph{non-transversal reflection contact} for $U$
does not occur in $\overline{H_\lambda}$.
\end{theorem}

For the fractional Laplacian, Theorem~\ref{thm:VerbesserteQuant}
bounds the infimum of $R-r$ over all concentric balls with
$B_r(x)\subseteq\Omega\subseteq B_R(x)$ in terms of the Lipschitz
seminorm of $\phi\ast u$ on the full outer normal image.
The estimate requires additional boundary regularity and positive
distance between the normal image and $\overline\Omega$.

\subsection{Structure of the paper}

Section~\ref{sec:preliminaries} collects the maximum principles
and geometric preliminaries. We prove the symmetry results in
Section~3 and Theorem~\ref{thm:Berglemma} in Section~4.
In Section~\ref{sec:quantitative-stability} we combine a reflection
estimate on the normal image with the strip estimate of Dipierro,
Poggesi, Thompson, and Valdinoci
\cite{dipierro2023quantitativestabilityoverdeterminednonlocal}.
The appendix gives the $C^{1,1}$ counterexample to tangential
transport under the outer normal map.

\begin{remark}
    In dimension one, Theorem~\ref{thm:I-TorsionLinear} follows
    from the interior touching argument, and
    Theorem~\ref{thm:I-TorsionlinearStern} is immediate because
    bounded star-shaped domains are intervals.
    The connectedness assumption in
    Theorem~\ref{thm::I-TorsionlinearFernFeld} cannot hold,
    since $\mathbb{R}\setminus\overline{\Omega}$ has at least
    two connected components for every nonempty bounded set
    $\Omega$.
    The contact assumption in
    Theorem~\ref{thm:I-TorsionLinearBerg} is also impossible,
    since $(p-q)\cdot e=0$ implies $p=q$, contrary to
    $|p-q|=t>0$.

The stability estimate in Theorem~\ref{thm:VerbesserteQuant}
also holds in dimension one. For intervals, $\rho(\Omega)=0$.
If $\Omega$ is disconnected, the moving plane from the right
stops at the midpoint of the rightmost interval.
Every other component lies in $\Omega\setminus\Omega^\star$,
has length at least $2\mathfrak r_\Omega$, and is at distance
at least $\mathfrak r_\Omega$ from $T_\star$.
Equations~\eqref{eq:quant-weighted-defect}
and~\eqref{eq:UballEstimate2} therefore give a positive lower
bound for the deficit depending only on the stated data.
The estimate follows from
$\rho(\Omega)\leq\operatorname{diam}(\Omega)$
after enlarging the constant.
\end{remark}
\section{Preliminaries}
\label{sec:preliminaries}
\subsection{Nonlocal operators and maximum principles}
\label{subsec:nonlocal-operators}

Throughout this subsection, $J$ satisfies \eqref{eq:J1} and has a
nonincreasing radial profile. We consider the symmetric bilinear form
\begin{equation}\label{eq:Jenergie}
    \mathcal{J}(u,v)
    :=\frac12\int_{\mathbb{R}^n}\int_{\mathbb{R}^n}
    (u(x)-u(y))(v(x)-v(y))J(x-y)\,dx\,dy
\end{equation}
and, for an open set $\Omega\subset\mathbb{R}^n$, the energy space
\begin{equation}\label{eq:Domäne}
    \mathcal{D}(\Omega)
    :=\left\{
    u\in L^2(\mathbb{R}^n):
    \mathcal{J}(u,u)<\infty,\quad
    u=0\ \text{a.e. in }\mathbb{R}^n\setminus\Omega
    \right\}.
\end{equation}
If $\Omega$ is bounded, then
\begin{equation}\label{eq:JDE}
    \Lambda_1(\Omega)
    :=\inf_{u\in\mathcal{D}(\Omega)\setminus\{0\}}
    \frac{\mathcal{J}(u,u)}{\|u\|_{L^2(\Omega)}^2}
    >0,
\end{equation}
and $\mathcal{D}(\Omega)$ is a Hilbert space with inner product
$\mathcal{J}$, by
\cite[equation~(2.1) and Proposition~2.2]{jarohs2014symmetryantisymmetricmaximumprinciples}.
Moreover, $\mathcal{J}$ is a closed, densely defined form in
$L^2(\Omega)$. Its associated self-adjoint operator agrees on
$C_c^2(\Omega)$ with the operator $I$ introduced above, by
\cite[Corollary~2.4]{jarohs2014symmetryantisymmetricmaximumprinciples}.

For supersolutions with nonzero exterior values, we also use
\[
    \mathcal{V}(\Omega)
    :=\left\{
    u\in L^2_{\mathrm{loc}}(\mathbb{R}^n):
    \int_\Omega\int_{\mathbb{R}^n}
    (u(x)-u(y))^2J(x-y)\,dy\,dx<\infty
    \right\}.
\]
This is the translation-invariant case of the space introduced in
\cite[Definition~2.1]{jarohs2018strongmaximumprinciplenonlocal}.
\begin{defi}\label{defi:JSchwacheLösung}
    A function $u\in\mathcal{D}(\Omega)$ is a weak solution of
    \begin{equation}\tag{I-P}\label{eq:JPDE}
        \begin{cases}
            Iu=f(x,u) & \text{in }\Omega,\\
            u=0 & \text{in }\mathbb{R}^n\setminus\Omega,
        \end{cases}
    \end{equation}
    if, for every $\varphi\in\mathcal D(\Omega)$,
    $f(\cdot,u)\varphi\in L^1(\Omega)$ and
    \begin{equation}\label{eq:JschwacheLösung}
        \mathcal{J}(u,\varphi)
        =\int_\Omega f(x,u(x))\varphi(x)\,dx.
    \end{equation}
    A weak supersolution of $Iu=f(x,u)$ in $\Omega$ is defined by
    replacing equality in \eqref{eq:JschwacheLösung} with $\geq$ and
    restricting to nonnegative test functions. In this case,
    $u\in\mathcal{V}(\Omega)$ is sufficient, and any exterior condition
    is stated separately.
\end{defi}

Suppose now that $\Omega$ is bounded. By \eqref{eq:JDE} and the
Riesz representation theorem, there is a unique
$u\in\mathcal{D}(\Omega)$ satisfying
\[
    \mathcal{J}(u,\varphi)=\int_\Omega\varphi(x)\,dx
    \qquad\text{for every }\varphi\in\mathcal{D}(\Omega).
\]
\begin{defi}\label{defi:I-Torsion}
    This function is called the solution of the $I$-torsion problem
    \eqref{eq:I-TorsionGl}.
\end{defi}
The weak maximum principle
\cite[Proposition~2.3]{jarohs2018strongmaximumprinciplenonlocal}
gives $u\geq0$ almost everywhere in $\mathbb{R}^n$.
Applying
\cite[Theorem~1.1]{jarohs2018strongmaximumprinciplenonlocal}
to each connected component of $\Omega$, and using $Iu=1$ to
exclude the zero alternative on each component, we obtain
\begin{equation}\label{eq:I-TorsionPositivity}
    \operatorname*{ess\,inf}_{K}u>0
    \qquad\text{for every compact set }K\subset\Omega.
\end{equation}

We next recall the maximum principles for antisymmetric
supersolutions used in the moving-plane argument. Let $H$ be an
open affine half-space, and let $\sigma_H(x)=\bar{x}$ denote reflection
across $\partial H$. The radial symmetry and monotonicity of $J$ give
\begin{equation}\tag{J2}\label{eq:J2}
    \begin{aligned}
        J(\bar{x}-\bar{y})&=J(x-y)
        &&\text{for }x,y\in\mathbb{R}^n,\ x\neq y,\\
        J(x-y)&\geq J(x-\bar{y})
        &&\text{for }x,y\in H,\ x\neq y.
    \end{aligned}
\end{equation}
The second inequality is strict if $\widetilde{J}$ is strictly
decreasing.

Let $U\subset H$ be open and bounded, and let $c\in L^\infty(U)$.
In the setting used below, an antisymmetric supersolution of
\begin{equation}\tag{A}\label{eq:Antisymm}
    Iv=c(x)v\quad\text{in }U,
    \qquad
    v\geq0\quad\text{in }H\setminus U
\end{equation}
is a function $v\in L^2(\mathbb{R}^n)$ such that
$v\circ\sigma_H=-v$ almost everywhere,
$v\in\mathcal{V}(U')$ for some bounded open set $U'$ with
$\overline{U}\subset U'=\sigma_H(U')$,
$v\geq0$ almost everywhere in $H\setminus U$, and
\[
    \mathcal{J}(v,\varphi)
    \geq\int_U c(x)v(x)\varphi(x)\,dx
    \qquad
    \text{for every }\varphi\in\mathcal{D}(U),\ \varphi\geq0.
\]
These conditions imply the requirements of
\cite[Definition~3.3]{jarohs2014symmetryantisymmetricmaximumprinciples}.

The antisymmetric maximum principle
\cite[Proposition~3.5]{jarohs2014symmetryantisymmetricmaximumprinciples}
yields $v\geq0$ almost everywhere in $H$ whenever
\[
    \|c^+\|_{L^\infty(U)}<\Lambda_1(U),
    \qquad c^+:=\max\{c,0\}.
\]
By
\cite[Lemma~2.1]{jarohs2014symmetryantisymmetricmaximumprinciples},
$\Lambda_1(U)\to\infty$ as $|U|\to0$, uniformly over bounded
open sets $U$. Thus the condition holds on sets of sufficiently
small measure when $\|c^+\|_{L^\infty(U)}$ has a fixed bound.
For $c=0$, it holds on every bounded open set $U$, without a
restriction on its measure.

If $\widetilde{J}$ is strictly decreasing, the strong antisymmetric
maximum principle
\cite[Proposition~3.6]{jarohs2014symmetryantisymmetricmaximumprinciples}
applies to every antisymmetric supersolution $v$ of
\eqref{eq:Antisymm} that is nonnegative almost everywhere in $H$.
It gives the alternative
\[
    v=0\quad\text{a.e. in }\mathbb{R}^n
    \qquad\text{or}\qquad
    \operatorname*{ess\,inf}_{K}v>0
    \quad\text{for every compact set }K\subset U.
\]

Under this strict monotonicity assumption,
Theorems~\ref{thm:I-TorsionLinear},
\ref{thm::I-TorsionlinearFernFeld},
and~\ref{thm:I-TorsionLinearBerg}
extend to weak solutions
$u\in\mathcal{D}(\Omega)\cap L^\infty(\Omega)$ of
\eqref{eq:JPDE} with right-hand side $f(u)$, where
$f\colon[0,\infty)\to\mathbb{R}$ is locally Lipschitz and
$u>0$ almost everywhere in $\Omega$.
The extension follows by combining the strong antisymmetric
maximum principle with the small-volume maximum principle
and adapting the proofs as in
\cite[proof of Theorem~1.2]{Gatti_2026}.
For weak solutions, the continuation step is justified by the
Lusin argument in
\cite[Section~4]{jarohs2014symmetryantisymmetricmaximumprinciples}.

\medskip
For the quantitative result in Section~\ref{sec:quantitative-stability},
we specialize to the fractional Laplacian. Fix $s\in(0,1)$ and set
\begin{equation}\label{eq:frakKonstante}
    J(z)=c_{n,s}|z|^{-n-2s},
    \qquad
    c_{n,s}:=\frac{4^s\Gamma(n/2+s)}{\pi^{n/2}|\Gamma(-s)|},
    \qquad I=(-\Delta)^s.
\end{equation}
The space $\mathcal D(\Omega)$ then equals
$\{v\in H^s(\mathbb R^n):v=0\text{ a.e. in }\Omega^c\}$.
In that section, $u$ is a positive bounded weak solution of
\eqref{eq:JPDE} with right-hand side $f(u)$ and
$f\in C^{0,1}_{\mathrm{loc}}([0,\infty))$.
We use the notation
\begin{equation}\label{eq:quant-norms}
    L_f:=\|f\|_{C^{0,1}([0,\|u\|_{L^\infty(\mathbb R^n)}])},
    \qquad
    \|u\|_{L_s(\mathbb R^n)}
    :=\int_{\mathbb R^n}\frac{|u(x)|}{1+|x|^{n+2s}}\,dx.
\end{equation}
For $C^2$ boundaries, these solutions have a representative in
$C^s(\mathbb R^n)\cap C^1_{\mathrm{loc}}(\Omega)$ by
\cite[Corollary~1.6(a)]{rosoton2012dirichletproblemfractionallaplacian}.
We use this representative in the quantitative arguments.
If $f(0)\geq0$, the lower bound from
\cite[Corollary~3.4]{dipierro2023quantitativestabilityoverdeterminednonlocal}
gives
\begin{equation}\label{eq:UballEstimate2}
    u(x)\geq C'\mathfrak r_\Omega^s d_{\partial\Omega}(x)^s
    \qquad\text{for every }x\in\Omega,
\end{equation}
where $\mathfrak r_\Omega>0$ is a radius for a uniform interior
ball condition and
\begin{equation}\label{eq:C-prime}
    C':=
    \frac{C(n,s)\bigl(f(0)+\|u\|_{L_s(\mathbb R^n)}\bigr)}
    {\max\{1,\operatorname{diam}(\Omega)\}^{n+2s}
        \bigl(1+\operatorname{diam}(\Omega)^{2s}L_f\bigr)}.
\end{equation}

\subsection{Moving planes and positive reach}
\begin{lemma}\label{thm:movingPlanes}
Let $\Omega$ be as in Definition~\ref{defi:movingPlanes}, and assume
in addition that
$r_\Omega:=\operatorname{reach}\overline\Omega>0$.
For $s\in(0,r_\Omega)$, set
\[
    G:=G_s:=\{d_\Omega<s\},
    \qquad
    G_\lambda:=G\cap H_\lambda,
    \qquad
    G^\lambda:=\sigma_\lambda(G),
    \qquad
    G_H^\lambda:=\sigma_\lambda(G_\lambda).
\]
Define its critical height by
\[
    \lambda_\star(G)
    :=\inf\bigl\{\lambda\in\mathbb R:
    G_H^\mu\subseteq G
    \text{ for every }\mu\in(\lambda,\infty)\bigr\}.
\]
Then
\[
    \lambda_\star=\lambda_\star(G)\leq\Lambda(\Omega).
\]
At the critical height $\lambda_\star$, at least one of the
following configurations occurs for $G$.
\begin{enumerate}
    \item There exists an \emph{interior touching point}
    \[
        x_{\lambda_\star}
        \in\partial G\cap\partial G^{\lambda_\star}
        \cap H^{\lambda_\star}.
    \]

    \item There exists a \emph{non-transversal intersection point}
    \[
        x_{\lambda_\star}
        \in T_{\lambda_\star}\cap\partial G
        \cap\partial G^{\lambda_\star},
        \qquad
        e\in T_{x_{\lambda_\star}}\partial G
        \cap T_{x_{\lambda_\star}}\partial G^{\lambda_\star}.
    \]
\end{enumerate}
\end{lemma}

\begin{proof}[Proof sketch]
The inequality $\lambda_\star\leq\lambda_\star(G)$ follows by
applying the argument in \cite[proof of Lemma~3.1]{Gatti_2026}
at each height $\lambda\geq\lambda_\star(G)$, which yields
$\Omega_H^\lambda\subseteq\Omega$.

Conversely, let $\mu>\lambda_\star$ and $z\in G\cap H_\mu$.
Choose $y\in\Omega$ with $|z-y|<s$.
If $y\in H_\mu$, then $\sigma_\mu(y)\in\Omega$ and
$|\sigma_\mu(z)-\sigma_\mu(y)|<s$.
Otherwise,
$|\sigma_\mu(z)-y|\leq|z-y|<s$.
Thus $G_H^\mu\subseteq G$, proving
$\lambda_\star(G)\leq\lambda_\star$.
The bound $\lambda_\star\leq\Lambda(\Omega)$ is immediate from
the definition.
Finally, since $\partial G$ is of class $C^{1,1}$, the classical
moving-plane alternative gives the two configurations above,
see \cite[Section~5.2]{fraenkel2000maximum}.
\end{proof}
\section{Proofs of symmetry results}

\subsection{Proofs of Theorems~\ref{thm:I-TorsionLinear}
    and~\ref{thm:I-TorsionLinearBerg}}
\begin{lemma}\label{lem:norDist}
    Let $X\subset\mathbb{R}^n$ have reach $r_X>0$, and let $t>0$. Define
    \begin{equation*}
        N_t:\operatorname{nor}X\to\mathbb{R}^n,\qquad(x,\nu)\longmapsto x+t\nu.
    \end{equation*}
    Then $\{d_X=t\}\subset N_t(\operatorname{nor}X)$.
    If $t\in(0,r_X]$, then
    \begin{equation*}
        \{d_X=t\}=N_t(\operatorname{nor}X).
    \end{equation*}
\end{lemma}
\begin{proof}
    Let $p\in\{d_X=t\}$ and choose a nearest point $x\in\partial X$.
    Take $q\in(x,p)$ with $\rho:=|q-x|<r_X$.
    Since $B_t(p)\cap X=\emptyset$ and
    \[
        \overline B_\rho(q)\setminus\{x\}\subset B_t(p),
    \]
    we have $\Pi_X(q)=x$.
    Definition~\ref{defi:nor} gives $(x,\nu)\in\operatorname{nor}X$
    for $\nu:=(p-x)/t$. Thus $p=x+t\nu$, proving the inclusion.

    By Theorem~4.8(2), (12)
    in~\cite{6fe0bdee-acb9-3218-a361-f3d025305446}, we have
    \begin{equation}\label{eq:distanceNormEq}
        d_X(x+t\nu)=t
        \qquad \text{for all } (x,\nu)\in\operatorname{nor}X
        \text{ and } t\in(0,r_X).
    \end{equation}
    If $r_X<\infty$, continuity of $d_X$ extends this identity to $t=r_X$.
    This proves the reverse inclusion for $0<t\leq r_X$.

\end{proof}

\begin{proof}[Proof of Theorem~\ref{thm:I-TorsionLinear}]
    Suppose that $\Omega$ is not a ball. Choose a moving-plane direction
    in which $\Omega$ is not symmetric about the critical hyperplane.
    After a rotation and a translation, assume that this direction is
    $e_1$ and $\lambda_\star=0$. Set $G=G_s:=\{d_\Omega<s\}$ for
    $s\in(0,\min\{r_\Omega,t\})$.

    Since $\Omega\neq\Omega^\star$ and
    $|\Omega|=|\Omega^\star|$, \cite[Lemma~3.2]{Gatti_2026} yields
    $|\Omega\setminus\Omega^\star|>0$. Since Lemma~\ref{thm:movingPlanes} gives
    $\Omega_H^\star\subset\Omega$, we have
    \begin{equation*}
        \Omega_\star\subset\Omega^\star\cap H_\star,
        \qquad
        \Omega_H^\star\subset\Omega\cap H^\star.
    \end{equation*}
    Moreover,
    $\Omega\setminus\Omega^\star =\Omega\cap H^\star\setminus\Omega_H^\star$.
    Thus, neglecting the null set $\Omega\cap T_\star$, we obtain
    \begin{equation}\label{eq:MengenZerlegung}
        \Omega
        =(\Omega_\star\ \dot\cup\ \Omega_H^\star)\ \dot\cup\
        (\Omega\setminus\Omega^\star).
    \end{equation}
    Set $r:=t-s$. Replacing $(\phi,c)$ by $(-\phi,-c)$ if needed
    and using continuity, choose $a\in(0,r)$ such that
    $\widetilde{\phi}'>0$ on $(0,\operatorname{diam}(\Omega)+t+2a]$.
    Hence,
    \begin{equation*}
        \widetilde{\phi}'
        \in C^{0,1}\bigl([t-a,t+a+\operatorname{diam}(\Omega)]\bigr),
        \qquad
        u\in L^2(\Omega).
    \end{equation*}
    For $x\in D_a:=\{t-a<d_\Omega<t+a\}$, differentiation under the
    integral sign yields
    \begin{equation*}
        F:=\phi\ast u,
        \qquad
        \nabla F(x)
        =\int_\Omega
        \widetilde{\phi}'(|x-y|)
        u(y)\frac{x-y}{|x-y|}\,dy.
    \end{equation*}
    Since the map $\xi\mapsto\xi/|\xi|$ is Lipschitz continuous on
    $\overline{B}_{t+a+\operatorname{diam}(\Omega)}(0) \setminus B_{t-a}(0)$, standard estimates give
    \begin{equation*}
        |\nabla F(x)-\nabla F(x')|
        \leq L|x-x'|
    \end{equation*}
    for all $x,x'\in D_a$ and some $L>0$.
    Moreover, $t-a<|x-y|\leq\operatorname{diam}(\Omega)+t+a$
    for $x\in D_a$ and $y\in\Omega$, so
    $\widetilde{\phi}'(|x-y|)>0$ throughout the integrals below.

    Let $x\in D_a\cap\overline{H_\star}$; then
    $0\leq x_1<\Lambda(\Omega)+t+a$. If
    $x_1\in[0,\Lambda(\Omega))$, the decomposition
    \begin{equation*}
        \Omega
        =(\Omega_{x_1}\ \dot\cup\ \Omega_H^{x_1})
        \ \dot\cup\
        (\Omega\setminus\Omega^{x_1}),
    \end{equation*}
    obtained analogously to \eqref{eq:MengenZerlegung}, gives
    \begin{equation}\label{eq:ZerlegungVonPartial1}
        \begin{aligned}
            \partial_1F(x)
            &=
            \int_{\Omega_{x_1}\ \dot\cup\ \Omega_H^{x_1}}
            \widetilde{\phi}'(|x-y|)
            u(y)\frac{x-y}{|x-y|}\cdot e_1\,dy\\
            &\quad+
            \int_{\Omega\setminus\Omega^{x_1}}
            \widetilde{\phi}'(|x-y|)
            u(y)\frac{x-y}{|x-y|}\cdot e_1\,dy\\
            &=\mathcal{A}_1(x)+\mathcal{A}_2(x).
        \end{aligned}
    \end{equation}
    By the change-of-variables theorem and
    $|x-\sigma_{x_1}(y)|=|x-y|$,
    \begin{equation*}
        \mathcal{A}_1(x)
        =
        \int_{\Omega_H^{x_1}}
        \widetilde{\phi}'(|x-y|)
        \bigl(u(y)-u(\sigma_{x_1}(y))\bigr)
        \frac{x-y}{|x-y|}\cdot e_1\,dy.
    \end{equation*}
    Let $v_\lambda:=u-u\circ\sigma_\lambda$. For
    $\lambda\in[0,\Lambda(\Omega))$, the triangle inequality for the energy
    seminorm shows that
    \begin{equation*}
        v_\lambda
        \in\mathcal{D}(\Omega\cup\sigma_\lambda(\Omega))
        \subset
        \mathcal{V}\bigl(B_1(\Omega\cup\sigma_\lambda(\Omega))\bigr)
    \end{equation*}
    and reflection invariance gives
    \begin{equation}\label{eq:IAparameterHaupt}
        \begin{cases}
            I v_\lambda=0
            & \text{in }\Omega_H^\lambda,\\[4pt]
            v_\lambda=u
            & \text{in }(\Omega\cap H^\lambda)\setminus\Omega_H^\lambda,\\[4pt]
            v_\lambda=0
            & \text{in }H^\lambda\setminus\Omega,
        \end{cases}
    \end{equation}
    in the antisymmetric weak sense of \eqref{eq:Antisymm}.
    By \eqref{eq:I-TorsionPositivity},
    $u>0$ almost everywhere in $\Omega$.
    Applying the antisymmetric maximum principle
    \cite[Proposition~3.5]{jarohs2014symmetryantisymmetricmaximumprinciples}
    with no zeroth-order term gives $v_\lambda\geq0$
    almost everywhere in $\Omega_H^\lambda$. Taking $\lambda=x_1$
    yields $\mathcal A_1(x)\geq0$, since
    \begin{equation*}
        \frac{x-y}{|x-y|}\cdot e_1>0
        \qquad
        \text{for }y\in\Omega_H^{x_1}.
    \end{equation*}
    Moreover, $\Omega\neq\Omega^{x_1}$.
    For $x_1=0$ this is our assumption. If $x_1>0$, symmetry about
    $T_{x_1}$ would imply
    \[
        2x_1=\inf_{z\in\Omega}z_1+\Lambda(\Omega)\leq0,
    \]
    where the inequality follows from $\Omega_H^\star\subset\Omega$.
    Thus \cite[Lemma~3.2]{Gatti_2026} gives
    $|\Omega\setminus\Omega^{x_1}|>0$.
    Since $u>0$ almost everywhere on this set, we have
    $\mathcal{A}_2(x)>0$ and hence $\partial_1F(x)>0$.

    If $x_1\in[\Lambda(\Omega),\Lambda(\Omega)+t+a)$, the inequality
    $\partial_1F(x)>0$ follows directly from
    \begin{equation*}
        \frac{x-y}{|x-y|}\cdot e_1>0
        \qquad
        \text{for }y\in\Omega
    \end{equation*}
    and $u>0$ almost everywhere in $\Omega$. Moreover, Lemma~\ref{lem:norDist} gives
    \begin{equation*}
        \partial\{d_\Omega\leq t\}
        \subseteq\{d_{\Omega}=t\}
        \subseteq N_t(\operatorname{nor}\overline{\Omega}).
    \end{equation*}
    Thus, all assumptions of Theorem~\ref{thm:Berglemma} are satisfied,
    and no \emph{non-transversal intersection point} can occur
    at the critical height $\lambda_\star$. More
    precisely,
    \begin{equation}\label{eq:NormalenAusrichtungSYm}
        \nu(p)\cdot e_1\geq c_0>0
        \qquad
        \text{for all }p\in\overline{H_\star}\cap\partial G,
    \end{equation}
    where $\nu\in C^{0,1}(\partial G,\mathbb{S}^{n-1})$ is the outer unit
    normal field of $\partial G$. Lemma~\ref{thm:movingPlanes}
    therefore gives an interior touching point
    $x_\star\in\partial G\cap\partial G^\star\cap H^\star$.
    Since $G_H^\star\subset G$, the outer normals of $G$ and $G^\star$
    agree at this touching point. Hence
    \[
        \nu(x_\star)
        =\nu(\sigma_\star(x_\star))
        -2\bigl(\nu(\sigma_\star(x_\star))\cdot e_1\bigr)e_1.
    \]
    By Theorem
    4.8 in~\cite{6fe0bdee-acb9-3218-a361-f3d025305446}, items (5) and
    (3),
    \begin{equation*}
        \nu(x_\star)
        =s^{-1}\bigl(x_\star-\Pi_{\overline{\Omega}}(x_\star)\bigr),
        \qquad
        \nu(x_\star)\cdot e_1\leq-c_0.
    \end{equation*}
    The latter inequality follows from \eqref{eq:NormalenAusrichtungSYm}.
    Item (2) yields
    \begin{equation*}
        \bigl(\Pi_{\overline{\Omega}}(x_\star),\nu(x_\star)\bigr),
        \bigl(\Pi_{\overline{\Omega}}(\sigma_\star(x_\star)),
        \nu(\sigma_\star(x_\star))\bigr)
        \in\operatorname{nor}\overline{\Omega}
    \end{equation*}
    and
    \begin{equation*}
        \begin{aligned}
            y_\star
            &:={}
            \Pi_{\overline{\Omega}}(x_\star)+t\nu(x_\star)
            \in N_t(\operatorname{nor}\overline{\Omega})\cap H^\star,\\
            \sigma_\star(y_\star)
            &={}
            \Pi_{\overline{\Omega}}(\sigma_\star(x_\star))
            +t\nu(\sigma_\star(x_\star))
            \in N_t(\operatorname{nor}\overline{\Omega})\cap H_\star.
        \end{aligned}
    \end{equation*}
    We now adapt the integral comparison in Case~1 of
    \cite[proof of Theorem~1.1]{Gatti_2026} to $\phi$.
    The prescribed convolution values are finite, so the following
    integrals converge absolutely. By radiality,
    $\phi(\sigma_\star(y_\star)-z)=\phi(y_\star-\sigma_\star(z))$.
    Subtracting the prescribed values gives
    \begin{equation*}
        0
        =
        (\phi\ast u)(y_\star)
        -(\phi\ast u)(\sigma_\star(y_\star))
        =
        \int_\Omega
        u(z)
        \bigl(
        \phi(y_\star-z)
        -\phi(y_\star-\sigma_\star(z))
        \bigr)\,dz
        =:\mathcal{I}.
    \end{equation*}
    Set $v_\star:=v_{\lambda_\star}$ and
    $\Delta(z):=\phi(y_\star-z)-\phi(y_\star-\sigma_\star(z))$
    for almost every $z\in\Omega$.
    By \eqref{eq:MengenZerlegung}, write
    $\mathcal I=\mathcal I_1+\mathcal I_2$, where
    \begin{equation}\label{eq:I_1}
        \mathcal{I}_1
        =
        \int_{\Omega\setminus\Omega^\star}
        u(z)\Delta(z)\,dz
    \end{equation}
    and
    \begin{equation}\label{eq:I_2}
        \begin{aligned}
            \mathcal{I}_2
            &=
            \int_{\Omega_\star\cup\Omega_H^\star}
            u(z)\Delta(z)\,dz\\
            &=
            \int_{\Omega_H^\star}
            v_\star(z)\Delta(z)\,dz.
        \end{aligned}
    \end{equation}
    Here we used reflection and $\Delta\circ\sigma_\star=-\Delta$.
    The comparison above gives $v_\star\geq0$ almost
    everywhere in $\Omega_H^\star$.
    The assumption $\widetilde{\phi}'>0$ on
    $(0,\operatorname{diam}(\Omega)+t+2a]$, together with
    \[
        |y_\star-z|<|y_\star-\sigma_\star(z)|
        \qquad(z\in\Omega\cap H^\star),
    \]
    implies that
    \begin{equation}\label{eq:IPV}
        \Delta(z)<0
        \qquad\text{for almost every }z\in\Omega\cap H^\star.
    \end{equation}
    If
    \[
        \{d_{\Omega}=t\}
        =N_t(\operatorname{nor}\overline{\Omega}),
    \]
    then the weaker assumption
    \[
        \widetilde{\phi}'(\rho)>0
        \qquad\text{for every }
        \rho\in[t,\operatorname{diam}(\Omega)+t]
    \]
    suffices to obtain \eqref{eq:IPV}.
    Since $u\Delta<0$ almost everywhere in
    $\Omega\setminus\Omega^\star$ and $v_\star\Delta\leq0$
    almost everywhere in $\Omega_H^\star$,
    \begin{equation*}
        0=\mathcal{I}=\mathcal{I}_1+\mathcal{I}_2
        \leq\mathcal{I}_1\leq0.
    \end{equation*}
    Thus $\mathcal I_1=0$, contradicting
    $|\Omega\setminus\Omega^\star|>0$ and $u\Delta<0$ there.
\end{proof}

The following proposition constructs a partial tubular neighborhood
from a $C^1$ part of a distance level, without assuming positive reach.
It serves as a preliminary step in the proof of
Theorem~\ref{thm:Berglemma}.
Together with Lemmas~\ref{lem:ReachAusDistanzniveau}
and~\ref{lem:norDist}, it is also used in the proofs of
Theorems~\ref{thm::I-TorsionlinearFernFeld},
\ref{thm:I-TorsionlinearStern},
and~\ref{thm:I-TorsionLinearBerg} to establish
\[
    \{d_\Omega=t\}=N_t(\operatorname{nor}\overline{\Omega}),
\]
which allows us to conclude by the normal-image argument
of Theorem~\ref{thm:I-TorsionLinear}.

\begin{proposition}\label{prop:VerlängerungDesTubes}
Let $X\subset\mathbb R^n$ be nonempty and closed, and let $t>0$.
Let $M\subset\{d_X=t\}$ be a $C^1$ hypersurface without boundary
with continuous unit normal field
$\eta:M\to\mathbb S^{n-1}$ such that
\[
    P:M\to\partial X,
    \qquad p\longmapsto p-t\eta(p),
\]
is well-defined. Then the map
\[
    N:M\times(0,t)\to\operatorname{int}U_X\setminus X,
    \qquad (p,\mu)\longmapsto p-(t-\mu)\eta(p),
\]
is a topological embedding. Its image
\[
    W:=N(M\times(0,t))
\]
is open in $\mathbb R^n$, and
$d_X\in C_{\mathrm{loc}}^{1,1}(W)$.

For every $s\in(0,t)$, set
\[
    X_s:=\{d_X\leq s\},
    \qquad r:=t-s.
\]
The map
\[
    P_r:M\to\partial X_s,
    \qquad p\longmapsto N(p,s)=p-r\eta(p),
\]
is an embedding. Its image
\[
    M_s:=N(M\times\{s\})=W\cap\partial X_s
\]
is relatively open in $\partial X_s$ and is a $C^{1,1}$
hypersurface with Lipschitz continuous unit normal field
\[
    \nu_s(y):=s^{-1}\bigl(y-\Pi_X(y)\bigr),
    \qquad
    \nu_s(P_r(p))=\eta(p).
\]
\end{proposition}

\begin{proof}
For $p\in M$ and $0<\mu<t$, set
\[
    a:=P(p)=p-t\eta(p)\in\partial X,
    \qquad
    q_\mu:=N(p,\mu)=a+\mu\eta(p).
\]
Since $d_X$ is $1$-Lipschitz,
\[
    \mu=d_X(p)-|p-q_\mu|
    \leq d_X(q_\mu)\leq|q_\mu-a|=\mu.
\]
Moreover, $B_t(p)\cap X=\emptyset$ and
\[
    \begin{aligned}
        \partial B_\mu(q_\mu)\cap\partial B_t(p)&=\{a\},\\
        \overline B_\mu(q_\mu)\setminus\{a\}&\subset B_t(p).
    \end{aligned}
\]
It follows that $q_\mu\in U_X$ and $\Pi_X(q_\mu)=a$.
In particular, if $x=N(p,\mu)$, then
\[
    \mu=d_X(x),
    \qquad
    p=\Pi_X(x)+\frac{t}{d_X(x)}
    \bigl(x-\Pi_X(x)\bigr).
\]
This proves injectivity of $N$.
By invariance of domain in product charts, the continuous
injection $N$ is open, hence an embedding with open image $W$. Thus
$W\subset\operatorname{int}U_X\setminus X$.

For every $s\in(0,t)$, we have $q_s\in\partial X_s$, since
$d_X(q_s)=s$ and
\[
    d_X(q_s+\varepsilon\eta(p))=s+\varepsilon
    \qquad\text{for }0<\varepsilon<t-s.
\]
Consequently,
\[
    M_s=W\cap\{d_X=s\}=W\cap\partial X_s.
\]
Restricting $N$ to $M\times\{s\}$ shows that $P_r$ is an embedding.

Let $p,p'\in M$, and write $a:=P(p)$ and $b:=P(p')$.
As in the proof of Theorem~4.8(7), (8)
in~\cite{6fe0bdee-acb9-3218-a361-f3d025305446},
squaring $|p-b|=|a-b+t\eta(p)|\geq t$ gives
\[
    \eta(p)\cdot(a-b)\geq-\frac{|a-b|^2}{2t}.
\]
Interchanging $p$ and $p'$ gives
\[
    \eta(p')\cdot(a-b)
    =-\eta(p')\cdot(b-a)
    \leq\frac{|a-b|^2}{2t}.
\]
Fix $\mu_0\in(0,t)$ and write
$x=N(p,\mu)$ and $x'=N(p',\mu')$, where
$0<\mu,\mu'\leq\mu_0$. Then
\[
    \begin{aligned}
        (x-x')\cdot(a-b)
        &=|a-b|^2+\mu\eta(p)\cdot(a-b)
          -\mu'\eta(p')\cdot(a-b)\\
        &\geq
          \left(1-\frac{\mu+\mu'}{2t}\right)|a-b|^2\\
        &\geq
          \left(1-\frac{\mu_0}{t}\right)|a-b|^2.
    \end{aligned}
\]
Since $a=\Pi_X(x)$ and $b=\Pi_X(x')$, the Cauchy--Schwarz
inequality yields
\begin{equation}\label{eq:tubeProjectionX}
    |\Pi_X(x)-\Pi_X(x')|
    \leq\frac{t}{t-\mu_0}|x-x'|
    \qquad
    \text{for }x,x'\in W\cap\{d_X\leq\mu_0\}.
\end{equation}

By Theorem~4.8(3), (5)
in~\cite{6fe0bdee-acb9-3218-a361-f3d025305446},
$d_X\in C^1(W)$ with
\[
    \nabla d_X(x)=\frac{x-\Pi_X(x)}{d_X(x)}.
\]
Together with \eqref{eq:tubeProjectionX}, this gives
$d_X\in C_{\mathrm{loc}}^{1,1}(W)$ and
$|\nabla d_X|=1$ on $W$.
The implicit function theorem therefore shows that
$M_s=W\cap\{d_X=s\}$ is a $C^{1,1}$ hypersurface for every
$s\in(0,t)$.
Its unit normal field $\nu_s=\nabla d_X|_{M_s}$ satisfies
$\nu_s(q_s)=\eta(p)$ and is Lipschitz continuous by
\eqref{eq:tubeProjectionX} with $\mu_0=s$.
\end{proof}

\begin{lemma}\label{lem:ReachAusDistanzniveau}
Let $X\subset\mathbb R^n$ be nonempty and closed, and let $t>0$.
Suppose that $\mathbb R^n\setminus X$ is connected and that
$S:=\{d_X=t\}$ is a nonempty embedded $C^1$ hypersurface
without boundary. Then
\[
    \operatorname{reach}X\geq t.
\]
\end{lemma}

\begin{proof}
Set
\[
    Y:=\mathbb R^n\setminus X,
    \qquad
    W:=\{0<d_X<t\}\cap\{d_X+d_S=t\}.
\]
Then $W$ is relatively closed in $\{0<d_X<t\}$.
For $x\in W$, let $a\in X$ and $p\in S$ be nearest points to $x$.
Since
\[
    t=d_X(p)\leq|p-a|
    \leq|p-x|+|x-a|=t,
\]
we have $|p-a|=t$ and $x\in(a,p)$.

Conversely, suppose that $p\in S$ and $a\in X$ satisfy
$|p-a|=t$. For every $x\in(a,p)$ and $q\in S$, the
$1$-Lipschitz continuity of $d_X$ gives
\[
    t=d_X(q)\leq d_X(x)+|x-q|.
\]
Taking the infimum over $q\in S$, we obtain
\[
    t\leq d_X(x)+d_S(x)
    \leq|x-a|+|x-p|=t.
\]
Thus $W$ is the union of these segments.
Moreover, $p-a\perp T_pS$, since
$q\mapsto|q-a|^2$ attains its minimum on $S$ at $p$.

Let $Q\subset Y$ be a graph neighborhood of a point of $S$
such that $S\cap Q$ separates $Q$ into two connected open
sets. On each of these sets, $d_X-t$ has constant strict sign.
Choose a side on which $d_X<t$, and let $\eta$ be the continuous
unit normal on $S\cap Q$ pointing away from this side.
For $q\in S\cap Q$ and all sufficiently small $h>0$, choose a
nearest point $a_h\in X$ to $q-h\eta(q)$. Then
\[
    |q-a_h|^2-2h\eta(q)\cdot(q-a_h)+h^2
    =d_X(q-h\eta(q))^2<t^2\leq|q-a_h|^2.
\]
Hence $\eta(q)\cdot(q-a_h)>h/2$.
Passing to a subsequence as $h\downarrow0$ gives
$a_h\to a\in X$ with
\[
    |q-a|=t,
    \qquad
    \eta(q)\cdot(q-a)\geq0.
\]
Since $q-a\perp T_qS$, it follows that
$a=q-t\eta(q)\in\partial X$.

By Proposition~\ref{prop:VerlängerungDesTubes}, applied to $M=S\cap Q$,
the set
\[
    \{q-(t-\mu)\eta(q):q\in S\cap Q,\ 0<\mu<t\}
\]
is open in $\mathbb R^n$ and contained in $U_X$.
Each such set is a union of segments contained in $W$.
Conversely, for each such segment $(a,p)$, choose a graph
neighborhood of $p$ and the side containing $(a,p)$ near $p$.
On this side $d_X<t$, and $\eta(p)=(p-a)/t$.
The union over all graph neighborhoods and sides with $d_X<t$
therefore equals $W$, so $W$ is open and $W\subset U_X$.

Each side of $Q\setminus S$ on which $d_X<t$ meets $W$, since
$q-h\eta(q)\in W$ for $q\in S\cap Q$ and all sufficiently small
$h>0$, with $\eta$ oriented as above. Since $W$ is relatively
open and closed in $\{0<d_X<t\}$, each such side is contained
in $W$ by connectedness.

Thus $W\cup\{d_X\geq t\}$ contains a neighborhood of $S$ and
is open in $Y$. Its complement relative to $Y$ is
$\{0<d_X<t\}\setminus W$, which is also open in $Y$.
Since $S$ is nonempty and $Y$ is connected, we obtain
\[
    W\cup\{d_X\geq t\}=Y.
\]
Hence $\{0<d_X<t\}=W\subset U_X$, which gives
$\operatorname{reach}X\geq t$.
\end{proof}

\begin{proof}[Proof of Theorem~\ref{thm:I-TorsionLinearBerg}]
    By assumption, $\Omega$ admits a non-transversal reflection
    contact at distance $t$ in some direction
    $e\in\mathbb{S}^{n-1}$.
    After a rotation and a translation, we may assume that
    $e=e_1$ and $\lambda_\star=0$.
    Thus there exist
    $p\in\overline{H_\star}$ and $q\in\partial\Omega$ such that
    \[
        d_\Omega(p)=|p-q|=t,
        \qquad p_1=q_1.
    \]
    Set
    \[
        \lambda_0:=p_1=q_1\geq0,
        \qquad v:=\frac{p-q}{t},
    \]
    so that $v\cdot e_1=0$.

    Fix an arbitrary $s\in(0,t)$ and set
    \[
        G=G_s:=\{d_\Omega<s\},
        \qquad r:=t-s.
    \]
    Replacing $\phi$ and $c$ by $-\phi$ and $-c$ if necessary,
    we may assume that $\widetilde{\phi}'>0$ on
    $[t,\operatorname{diam}(\Omega)+t]$.
    By continuity, choose $a\in(0,r)$ sufficiently small that
    \[
        \widetilde{\phi}'(\rho)>0
        \qquad
        \text{for every }
        \rho\in[t-a,\operatorname{diam}(\Omega)+t+2a].
    \]
    As in the proof of Theorem~\ref{thm:I-TorsionLinear},
    the function
    \[
        F:=\phi\ast u
    \]
    belongs to $C^{1,1}(D_a)$, where
    $D_a:=\{t-a<d_\Omega<t+a\}$.
    By assumption, $F=c$ on $\partial K_t$, where
    $K_t:=\{d_\Omega\leq t\}$.

    The antisymmetric comparison following
    \eqref{eq:IAparameterHaupt} uses only the moving-plane
    inclusions and remains valid without a reach assumption.
    In the decomposition \eqref{eq:ZerlegungVonPartial1},
    the paired integral is therefore nonnegative.
    The remaining integral is strictly positive whenever
    $\Omega\neq\Omega^{x_1}$, since $u>0$ almost everywhere
    in $\Omega$.
    As in that proof, $\Omega\neq\Omega^h$ for every $h>0$.
    For $x_1\geq\Lambda(\Omega)$, positivity follows directly
    from the integral formula for $\partial_1F$.
    Consequently,
    \[
        \partial_1F(x)>0
        \qquad
        \text{for every }x\in D_a\cap H_\star.
    \]
    If $\Omega^\star\neq\Omega$, the same conclusion holds
    on $D_a\cap\overline{H_\star}$.

    Suppose first that $\lambda_0>0$, or that
    $\lambda_0=0$ and $\Omega^\star\neq\Omega$.
    Theorem~\ref{thm:Berglemma} then applies at height
    $\lambda_0$.
    The point
    \[
        q_s:=q+sv
    \]
    satisfies $d_\Omega(q_s)=s$ and
    $(q_s)_1=\lambda_0$.
    Hence $\partial G$ is $C^{1,1}$ near $q_s$, and its outer
    unit normal has strictly positive $e_1$-component there.
    On the other hand, $B_s(q)\subset G$ is tangent to
    $\partial G$ at $q_s$, so this normal equals $v$.
    This contradicts $v\cdot e_1=0$.
    It remains to consider
    \[
        \lambda_0=\lambda_\star=0,
        \qquad \Omega^\star=\Omega.
    \]

    The moving-plane inclusions and this symmetry imply that
    every nonempty section of $\Omega$ parallel to $e_1$
    is an interval centered on $T_\star$.
    The same holds for $\overline{\Omega}$ and $G$.
    In particular,
    $\mathbb{R}^n\setminus\overline{\Omega}$ is connected.
    Indeed, each point of this complement can be moved along
    $e_1$ or $-e_1$, away from $T_\star$, to the exterior of
    a ball containing $\overline{\Omega}$.
    Since $n\geq2$, these paths can be joined outside that ball.

    Applying Theorem~\ref{thm:Berglemma} at every height
    $\lambda\in(0,\Lambda(\Omega)+t)$ and using reflection gives
    \[
        \{d_\Omega=t\}\setminus T_\star
        =\partial K_t\setminus T_\star.
    \]
    Let $z\in\{d_\Omega=t\}\cap T_\star$.
    The interval property of the sections of $\overline\Omega$
    implies that $h\mapsto d_\Omega(z+he_1)$ is nondecreasing
    for $h\geq0$. Indeed, for $0\leq h_1\leq h_2$ and
    $a=(a_1,a')\in\overline\Omega$, use $b=a$ if $a_1\leq h_1$
    and $b=(h_1,a')\in\overline\Omega$ otherwise. Then
    \[
        |z+h_1e_1-b|\leq|z+h_2e_1-a|,
    \]
    and taking the infimum over $a$ proves the claim.
    If $z\in\operatorname{int}K_t$, then, for all sufficiently
    small $h>0$, the point $z+he_1$ would also lie in
    $\operatorname{int}K_t$ and satisfy
    \[
        t=d_\Omega(z)\leq d_\Omega(z+he_1)\leq t.
    \]
    This contradicts the boundary identity away from $T_\star$.
    Since $\partial K_t\subseteq\{d_\Omega=t\}$ always holds,
    we have proved
    \begin{equation}\label{eq:contact-parallel-boundary}
        \partial K_t=\{d_\Omega=t\}.
    \end{equation}

    The same applications of Theorem~\ref{thm:Berglemma} show
    that $\partial G$ is locally $C^{1,1}$ on $H_\star$.
    Its outer unit normal $\nu$ satisfies
    \[
        y-s\nu(y)\in\overline{\Omega},
        \qquad
        d_\Omega\bigl(y+r\nu(y)\bigr)=t
        \qquad
        \text{for every }y\in\partial G\cap H_\star.
    \]
    Since $G^\star=G$, reflection gives the same conclusions
    on $\partial G\cap H^\star$.
    Thus, for every $y\in\partial G\setminus T_\star$,
    \[
        B_s\bigl(y-s\nu(y)\bigr)\subset G,
        \qquad
        B_r\bigl(y+r\nu(y)\bigr)
        \subset\mathbb{R}^n\setminus\overline G.
    \]

    The set $\partial G\setminus T_\star$ is dense in
    $\partial G$.
    Otherwise, a sufficiently small ball centered at a point
    of $\partial G\cap T_\star$ would contain no boundary
    points outside $T_\star$.
    By connectedness of each open half-ball and by symmetry,
    the two half-balls would then lie either both in $G$
    or both outside $G$.
    The first possibility contradicts the interval property
    of the sections of $G$, and the second contradicts the
    fact that the center belongs to $\partial G$.

    Now let $y\in\partial G\cap T_\star$ and choose
    $y_k\in\partial G\setminus T_\star$ with $y_k\to y$.
    Passing to a subsequence, we may assume that
    $\nu(y_k)\to w\in\mathbb{S}^{n-1}$.
    The closedness of $\overline{\Omega}$ and the continuity
    of $d_\Omega$ give
    \[
        y-sw\in\overline{\Omega},
        \qquad d_\Omega(y+rw)=t.
    \]
    Therefore,
    \[
        B_s(y-sw)\subset G,
        \qquad
        B_r(y+rw)\subset\mathbb{R}^n\setminus\overline G.
    \]
    The set $G$ has finitely many connected components, since
    each component contains a ball of radius $s$ and $G$ is bounded.
    Let $G_i$ be one of these components and let $y\in\partial G_i$.
    Choose $y_k\in G_i$ with $y_k\to y$ and
    $a_k\in\overline{\Omega}$ with $|y_k-a_k|<s$.
    Then $B_s(a_k)\subset G_i$.
    Passing to a subsequence, we obtain $a_k\to a$ with
    \[
        B_s(a)\subset G_i,
        \qquad |y-a|=s.
    \]
    The exterior supporting ball for $G$ at $y$ is also an
    exterior supporting ball for $G_i$.
    Thus every component satisfies the two-sided sphere condition
    with radius $\min\{s,r\}$.

    Moreover, the closures of distinct components are disjoint.
    Indeed, at a common boundary point their interior supporting
    balls of radius $s$ would both lie opposite the same exterior
    supporting ball and would therefore coincide.
    Applying
    \cite[Corollary~2]{lewicka2018domainstwosidedsupportingunit}
    to each component now gives $\partial G\in C^{1,1}$.

    Since
    \[
        \partial G=\{d_\Omega=s\}
    \]
    and $\mathbb{R}^n\setminus\overline{\Omega}$ is connected,
    Lemma~\ref{lem:ReachAusDistanzniveau} applies to
    $X=\overline{\Omega}$ and gives
    \[
        \operatorname{reach}\overline{\Omega}\geq s.
    \]
    The choice of $s\in(0,t)$ was arbitrary, so
    \[
        \operatorname{reach}\overline{\Omega}\geq t.
    \]
    Combining \eqref{eq:contact-parallel-boundary} with
    Lemma~\ref{lem:norDist} gives
    \[
        \partial K_t=\{d_\Omega=t\}
        =N_t(\operatorname{nor}\overline{\Omega}).
    \]
    Thus the prescribed data hold on the full outer normal image.
    In view of this identity and the observation following
    \eqref{eq:IPV}, the proof of
    Theorem~\ref{thm:I-TorsionLinear} applies under the present
    assumptions on $\widetilde{\phi}'$ and gives the conclusion.
\end{proof}

\subsection{Proofs of Theorems~\ref{thm::I-TorsionlinearFernFeld}
    and~\ref{thm:I-TorsionlinearStern}}

We first work with $F:=\phi\ast u$ on the boundary of the
closed parallel set $K:=\{d_\Omega\leq t\}$.
In the far-field case, nonvanishing of $\nabla F$ yields
$C^{1,1}$ regularity of $\partial K$, and connectedness of
the complement then gives $\partial K=\{d_\Omega=t\}$.
In the star-shaped fractional case, the gradient condition
follows from torsion scaling, while star-shapedness gives
the boundary identity directly.
Lemma~\ref{lem:ParallelrandRegularitaet} again yields
$C^{1,1}$ regularity.
In both cases, Lemma~\ref{lem:ReachAusDistanzniveau} gives
$\operatorname{reach}\overline{\Omega}\geq t$, and
Lemma~\ref{lem:norDist} then yields
\[
    \{d_\Omega=t\}=N_t(\operatorname{nor}\overline{\Omega}).
\]
\subsubsection{Proof of Theorem~\ref{thm::I-TorsionlinearFernFeld}}
\begin{lemma}\label{lem:FernfeldGradient}
    Under the assumptions of
    Theorem~\ref{thm::I-TorsionlinearFernFeld}, set
    \[
        D:=\{d_\Omega<t\},
        \qquad
        K:=\overline D=\{d_\Omega\leq t\},
        \qquad
        F:=\phi\ast u.
    \]
    Then
    \[
        F\in C_{\mathrm{loc}}^{1,1}
        \bigl(\mathbb{R}^n\setminus\overline{\Omega}\bigr),
    \]
    and $\nabla F\neq0$ in an open neighborhood of $\partial K$.
\end{lemma}

\begin{proof}
    Since $u\in L^1(\Omega)$ and
    $\phi\in C_{\mathrm{loc}}^{1,1}
    (\mathbb{R}^n\setminus\{0\})$,
    differentiation under the integral gives the asserted
    regularity and
    \begin{equation}\label{eq:FernfeldGradient}
        \nabla F(x)
        =\int_\Omega
        \widetilde{\phi}'(|x-y|)\,u(y)
        \frac{x-y}{|x-y|}\,dy,
        \qquad x\in\mathbb{R}^n\setminus\overline{\Omega}.
    \end{equation}

    Let $p\in\partial K$ and choose
    $q\in\overline{\Omega}$ with $|p-q|=d_\Omega(p)=t$.
    For every $y\in\Omega$, we have
    \[
        t\leq |p-y|
        \leq |p-q|+|q-y|
        \leq t+\operatorname{diam}(\Omega).
    \]
    Replacing $\phi$ by $-\phi$ if necessary, we may assume that
    $\widetilde{\phi}'>0$ on this interval.

    The far-field assumption gives
    \[
        \overline{\operatorname{conv}(\Omega)}\subseteq K.
    \]
    Hence $p$ does not belong to the interior of
    $\overline{\operatorname{conv}(\Omega)}$.
    A supporting or separating hyperplane therefore yields
    $e_p\in\mathbb{S}^{n-1}$ such that
    \[
        (p-y)\cdot e_p\geq0
        \qquad\text{for every }y\in\overline{\Omega}.
    \]
    Since $\Omega$ is open, this inequality is strict for
    every $y\in\Omega$.
    Together with \eqref{eq:FernfeldGradient} and
    \eqref{eq:I-TorsionPositivity}, this gives
    \[
        \nabla F(p)\cdot e_p>0.
    \]
    Thus $\nabla F\neq0$ on $\partial K$, and continuity
    gives the assertion in an open neighborhood of $\partial K$.
\end{proof}

\begin{lemma}\label{lem:ParallelrandRegularitaet}
    Let $X\subset\mathbb{R}^n$ be nonempty and compact,
    let $t>0$, and set
    \[
        K:=\{d_X\leq t\}.
    \]
    Suppose that $F$ is of class $C_{\mathrm{loc}}^{1,1}$
    in an open neighborhood of $\partial K$ and satisfies
    \[
        F=c,
        \qquad
        \nabla F\neq0
        \qquad\text{on }\partial K
    \]
    for some $c\in\mathbb{R}$.
    Then $K$ has a $C^{1,1}$ boundary.
\end{lemma}

\begin{proof}
    Fix $p\in\partial K$.
    By the implicit function theorem, there is a sufficiently
    small open cylinder $W$ around $p$ such that
    \[
        M:=\{F=c\}\cap W
    \]
    is a $C^{1,1}$ graph separating $W$ into two connected
    open sets $W^+$ and $W^-$.
    Since $\partial K\cap W\subset M$, neither of these sets
    meets $\partial K$.
    Each therefore lies entirely in $\operatorname{int}K$
    or entirely in $K^c$.

    Choose a nearest point $q\in X$ to $p$.
    Then $|p-q|=t$ and $B_t(q)\subset\operatorname{int}K$.
    This ball contains points arbitrarily close to $p$
    that do not lie on $M$.
    Likewise, since $p\in\partial K$ and $K^c$ is open,
    there are points of $K^c\setminus M$ arbitrarily close
    to $p$.
    Thus one of $W^+$ and $W^-$ lies in
    $\operatorname{int}K$ and the other in $K^c$.
    Consequently,
    \[
        \partial K\cap W=M,
    \]
    and $K$ has a $C^{1,1}$ boundary near $p$.
\end{proof}

\begin{lemma}\label{lem:DistanzniveauParallelrand}
    Let $X\subset\mathbb{R}^n$ be nonempty and compact
    with connected complement.
    Let $t>0$ and suppose that
    \[
        K:=\{d_X\leq t\}
    \]
    has a $C^1$ boundary.
    Then
    \begin{equation}\label{eq:Kugelrekonstruktion}
        X
        =
        \bigl\{
        b\in\mathbb{R}^n
        \mid \overline B_t(b)\subseteq K
        \bigr\},
    \end{equation}
    and
    \begin{equation}\label{eq:DistanzniveauParallelrand}
        \{d_X=t\}=\partial K.
    \end{equation}
    In particular, $d_X$ has no local maximum at any point
    of $\{d_X=t\}$.
\end{lemma}

\begin{proof}
    Let $\nu$ denote the outer unit normal field of $K$.
    Set
    \[
        E
        :=
        \bigl\{
        b\in\mathbb{R}^n
        \mid \overline B_t(b)\subseteq K
        \bigr\}
        =
        \{d_{K^c}\geq t\}.
    \]
    Then $E$ is compact and $X\subseteq E\subseteq K$.

    Let $b\in\partial E$.
    Since $b\in E$, we have $d_{K^c}(b)\geq t$.
    A strict inequality would imply $b\in\operatorname{int}E$,
    so $d_{K^c}(b)=t$.
    Choose $p\in\partial K$ with $|p-b|=t$ and a nearest
    point $q\in X$ to $p$.
    Since $d_X(p)=t$, the balls $B_t(b)$ and $B_t(q)$
    are both interior tangent balls to $K$ at $p$.
    Their outer unit normals at $p$ agree with $\nu(p)$,
    so
    \[
        b=p-t\nu(p)=q\in X.
    \]
    Thus $\partial E\subseteq X$.

    The set $E\cap X^c$ is relatively closed in $X^c$.
    It is also relatively open, since every point of
    $E\setminus X$ lies in $\operatorname{int}E$.
    By connectedness of $X^c$, it is therefore either empty
    or equal to $X^c$.
    The latter is impossible because $E$ is bounded and
    $X^c$ is unbounded.
    Hence $E=X$, proving \eqref{eq:Kugelrekonstruktion}.

    The inclusion $\partial K\subseteq\{d_X=t\}$ is immediate.
    Suppose that
    \[
        z\in\{d_X=t\}\cap\operatorname{int}K.
    \]
    Since $z\notin X=E$, we have
    \[
        0<\delta:=d_{K^c}(z)<t.
    \]
    Choose $p\in\partial K$ with $|z-p|=\delta$.
    The ball $B_\delta(z)$ is an interior tangent ball
    at $p$, so
    \[
        z=p-\delta\nu(p).
    \]
    A nearest point $q\in X$ to $p$ similarly satisfies
    $q=p-t\nu(p)$.
    Consequently,
    \[
        t=d_X(z)
        \leq |z-q|
        =t-\delta<t,
    \]
    a contradiction.
    Every point of this level set is therefore approached
    by points of $K^c=\{d_X>t\}$, which excludes a local maximum.
\end{proof}

\begin{proof}[Proof of Theorem~\ref{thm::I-TorsionlinearFernFeld}]
    Set
    \[
        D:=\{d_\Omega<t\},
        \qquad
        K:=\overline D=\{d_\Omega\leq t\},
        \qquad
        F:=\phi\ast u.
    \]
    By Lemma~\ref{lem:FernfeldGradient}, $F$ is of class
    $C_{\mathrm{loc}}^{1,1}$ near $\partial K$ and
    $\nabla F\neq0$ there.
    Since $F=c$ on $\partial K$ by assumption,
    Lemma~\ref{lem:ParallelrandRegularitaet}, applied to
    $X=\overline{\Omega}$, shows that $K$ has a
    $C^{1,1}$ boundary.

    Lemma~\ref{lem:DistanzniveauParallelrand} gives
    \[
        \{d_\Omega=t\}=\partial K.
    \]
    Thus the full distance level is a compact
    $C^{1,1}$ hypersurface without boundary.
    Lemma~\ref{lem:ReachAusDistanzniveau} yields
    \[
        \operatorname{reach}\overline{\Omega}\geq t,
    \]
    and Lemma~\ref{lem:norDist} then gives
    \[
        \partial K
        =\{d_\Omega=t\}
        =N_t(\operatorname{nor}\overline{\Omega}).
    \]
    Hence the overdetermined condition holds on the full
    outer normal image.
    In view of the observation following \eqref{eq:IPV},
    the proof of Theorem~\ref{thm:I-TorsionLinear} applies
    under the present assumptions on $\widetilde{\phi}'$
    and yields the conclusion.
\end{proof}

\subsubsection{Proof of Theorem~\ref{thm:I-TorsionlinearStern}}

\begin{lemma}\label{lem:SternGradient}
    Let $\Omega\subset\mathbb{R}^n$ be a bounded domain
    that is star-shaped with respect to the origin.
    Let $s\in(0,1)$ and let $u\in\mathcal{D}(\Omega)$
    solve the $I$-torsion problem \eqref{eq:I-TorsionGl}
    with $I=(-\Delta)^s$.
    Set
    \[
        \phi(z):=|z|^{-n-2s},
        \qquad
        F:=\phi\ast u
        \quad\text{on }\mathbb{R}^n\setminus\overline{\Omega}.
    \]
    Then
    \[
        F\in C^\infty
        \bigl(\mathbb{R}^n\setminus\overline{\Omega}\bigr),
    \]
    and
    \begin{equation}\label{eq:SternRadialeAbleitung}
        x\cdot\nabla F(x)<0
        \qquad
        \text{for every }
        x\in\mathbb{R}^n\setminus\overline{\Omega}.
    \end{equation}
\end{lemma}

\begin{proof}
    The regularity of $F$ follows by differentiation under
    the integral, since $u\in L^1(\Omega)$ and the kernel
    is smooth away from the origin.

    For $\tau>1$, define
    \[
        u_\tau(y):=\tau^{-2s}u(\tau y).
    \]
    By the scaling of the fractional Laplacian,
    $u_\tau\in\mathcal{D}(\tau^{-1}\Omega)$ is the torsion
    solution in $\tau^{-1}\Omega$.
    Since $\Omega$ is star-shaped,
    $\tau^{-1}\Omega\subseteq\Omega$.
    Thus $u-u_\tau$ is weakly $s$-harmonic in
    $\tau^{-1}\Omega$ and nonnegative almost everywhere
    outside this set.
    The weak comparison principle gives
    \[
        0\leq u_\tau\leq u
        \qquad\text{almost everywhere in }\mathbb{R}^n.
    \]
    Moreover, a change of variables yields
    \[
        \int_\Omega u_\tau(y)\,dy
        =\tau^{-n-2s}\int_\Omega u(y)\,dy.
    \]

    Fix $x\in\mathbb{R}^n\setminus\overline{\Omega}$.
    Since $\overline{\Omega}$ is also star-shaped,
    $\tau x\notin\overline{\Omega}$ for every $\tau>1$.
    A change of variables gives
    \[
        \begin{aligned}
            F(\tau x)
            &=\int_{\mathbb{R}^n}
              \frac{u(z)}{|\tau x-z|^{n+2s}}\,dz\\
            &=\tau^{-2s}
              \int_{\mathbb{R}^n}
              \frac{u(\tau y)}{|x-y|^{n+2s}}\,dy\\
            &=\int_\Omega
              \frac{u_\tau(y)}{|x-y|^{n+2s}}\,dy.
        \end{aligned}
    \]
    Set
    \[
        m_x:=\min_{y\in\overline{\Omega}}
        |x-y|^{-n-2s}>0.
    \]
    Since $u-u_\tau\geq0$, we obtain
    \[
        \begin{aligned}
            F(x)-F(\tau x)
            &=\int_\Omega
              \frac{u(y)-u_\tau(y)}{|x-y|^{n+2s}}\,dy\\
            &\geq
              m_x\bigl(1-\tau^{-n-2s}\bigr)
              \int_\Omega u(y)\,dy.
        \end{aligned}
    \]
    Dividing by $\tau-1$ and letting $\tau\downarrow1$ gives
    \[
        -x\cdot\nabla F(x)
        \geq
        (n+2s)m_x\int_\Omega u(y)\,dy
        >0,
    \]
    where the last inequality follows from
    \eqref{eq:I-TorsionPositivity}.
\end{proof}

\begin{lemma}\label{lem:SternDistanzniveau}
    Let $\Omega\subset\mathbb{R}^n$ be a bounded domain
    that is star-shaped with respect to the origin.
    For $t>0$, set
    \[
        D:=\{d_\Omega<t\},
        \qquad
        K:=\overline D=\{d_\Omega\leq t\}.
    \]
    Then $D$ is star-shaped with respect to the origin,
    $\mathbb{R}^n\setminus\overline{\Omega}$ is connected,
    and
    \begin{equation}\label{eq:SternDistanzniveau}
        \partial D=\partial K=\{d_\Omega=t\}.
    \end{equation}
    In particular, $d_\Omega$ has no local maximum at
    any point of $\{d_\Omega=t\}$.
\end{lemma}

\begin{proof}
    Since $\Omega$ is star-shaped with respect to the origin,
    $\alpha\Omega\subseteq\Omega$ for $0\leq\alpha\leq1$.
    Hence
    \begin{equation}\label{eq:SternDistanzSkalierung}
        d_\Omega(\alpha x)\leq\alpha d_\Omega(x)
        \qquad
        \text{for }x\in\mathbb{R}^n,\quad 0\leq\alpha\leq1.
    \end{equation}
    Thus $D$ is star-shaped with respect to the origin.
    For $p\in\{d_\Omega=t\}$, applying
    \eqref{eq:SternDistanzSkalierung} also to
    $x=\beta p$ and $\alpha=\beta^{-1}$ gives
    \[
        d_\Omega(\alpha p)<t<d_\Omega(\beta p)
        \qquad
        \text{whenever }0\leq\alpha<1<\beta.
    \]
    It follows that $p\in\partial D\cap\partial K$ and
    that $d_\Omega$ has no local maximum at $p$.
    The reverse boundary inclusions follow from continuity
    of $d_\Omega$, proving \eqref{eq:SternDistanzniveau}.

    Finally, $\overline{\Omega}$ is also star-shaped.
    For every $x\in\mathbb{R}^n\setminus\overline{\Omega}$,
    the ray
    \[
        \{\beta x:\beta\geq1\}
    \]
    therefore remains in this complement.
    Any two points of the complement can be joined by
    outward radial segments and a path on a sufficiently
    large sphere.
    Hence $\mathbb{R}^n\setminus\overline{\Omega}$ is connected.
\end{proof}

\begin{proof}[Proof of Theorem~\ref{thm:I-TorsionlinearStern}]
    Multiplying the potential by $-1/c_{n,s}$ preserves constancy.
    Denoting the resulting prescribed value again by $c$, set
    \[
        \phi(z)=|z|^{-n-2s},
        \qquad F:=\phi\ast u.
    \]
    Set
    \[
        D:=\{d_\Omega<t\},
        \qquad
        K:=\overline D=\{d_\Omega\leq t\}.
    \]
    By Lemma~\ref{lem:SternDistanzniveau},
    $\mathbb{R}^n\setminus\overline{\Omega}$ is connected and
    \[
        \partial K=\{d_\Omega=t\}.
    \]
    The overdetermined condition therefore gives
    $F=c$ on $\partial K$.
    Lemma~\ref{lem:SternGradient} shows that $F$ is smooth
    and $\nabla F\neq0$ in a neighborhood of $\partial K$.
    Applying Lemma~\ref{lem:ParallelrandRegularitaet}
    with $X=\overline{\Omega}$, we conclude that
    $\partial K$ is of class $C^{1,1}$.

    Thus the full distance level is a compact
    $C^{1,1}$ hypersurface without boundary.
    Lemma~\ref{lem:ReachAusDistanzniveau} yields
    \[
        \operatorname{reach}\overline{\Omega}\geq t,
    \]
    and Lemma~\ref{lem:norDist} gives
    \[
        \{d_\Omega=t\}
        =N_t(\operatorname{nor}\overline{\Omega}).
    \]
    Hence the overdetermined condition holds on the full
    outer normal image.
    Since $\widetilde{\phi}'$ does not vanish on $(0,\infty)$,
    Theorem~\ref{thm:I-TorsionLinear} applies and shows that
    $\Omega$ is a ball.
\end{proof}

\section{Proof of Theorem~\ref{thm:Berglemma}}

\noindent\textbf{Notation.}
For $z=(z_1,z')\in\mathbb R\times\mathbb R^{n-1}$, we write
$\pi_1(z):=z_1$ and $\pi_x(z):=z'$. For
$A\subset\mathbb R^{n-1}$, let
$B'_\epsilon(A):=\{x:d_A(x)<\epsilon\}$.
We retain $U,D,K_t,D_a,s$ and $r=t-s$ from
Theorem~\ref{thm:Berglemma}, and set
$D_\lambda:=D\cap\overline H_\lambda$.
After the normalization $\lambda=0$ used below, the auxiliary
objects introduced in the proof are summarized by
\[
    \begin{aligned}
        G(x)&=(g(x),x),
        &R_\lambda&=\{x:g(x)\ge0\},\\
        M&=G(W),
        &\mathcal P&=P_r(M),\\
        E_i&=\pi_x(\Sigma_i^+),
        &G_0(x)&=(g_0(x),x),\\
        \Psi_\mu(x)&=G_0(x)+\mu\nu(G_0(x)),
        &T_\mu&=\pi_x\circ\Psi_\mu.
    \end{aligned}
\]
Here $g$ is the falling-ball height, $W$ is an open neighborhood of
$R_\lambda$, and $\Sigma_i^+$ is a connected component of
$\partial U\cap H_\lambda$. The function $g_0$ represents a covered
component as a graph. The normal field $\nu$ is initially defined
only on the covered part $\mathcal P$ of $\partial U$.

\begin{proof}[Proof of Theorem~\ref{thm:Berglemma}]
    Without loss of generality, assume that $\lambda=0$.
    Basic properties of the distance function yield
    \begin{equation*}
        D=\{d_\Omega=t\}=\{d_U=r\},
        \qquad D_a=\{r-a<d_U<r+a\}.
    \end{equation*}
    Also, $K_t=\{d_U\leq r\}$. Moreover,
    \[
        \overline U=\{d_\Omega\le s\},
        \qquad \partial U=\{d_\Omega=s\}.
    \]

    To describe $D_\lambda$, we lower a closed ball of radius $r$
    in the negative $e_1$-direction until it first meets
    $\overline U$. Its stopping height is
    \begin{equation*}
        g(x):=\inf\bigl\{h\in\mathbb R:
        \overline B_r((y,x))\cap\overline U=\emptyset
        \text{ for every }y>h\bigr\},
        \qquad x\in\mathbb R^{n-1}.
    \end{equation*}
    If no contact occurs, then $g(x)=-\infty$. Set
    \begin{equation*}
        R:=g^{-1}(\mathbb R),
        \qquad G(x):=(g(x),x)\quad(x\in R),
        \qquad R_\lambda:=g^{-1}([0,\infty)).
    \end{equation*}
    Boundedness of $U$ and continuity of the distance function give
    \begin{equation}\label{eq:Berg-envelope}
        d_U(G(x))=r,
        \qquad d_U(G(x)+\tau e_1)>r
        \quad\text{for every }x\in R\text{ and }\tau>0.
    \end{equation}
    In particular, $G(x)\in\partial K_t$ for every $x\in R$.
    Passing to limits of first-contact centers shows that $g$ is
    upper semicontinuous. Indeed, if $x_k\to x$ and
    $\limsup_k g(x_k)>g(x)$, a subsequence of the bounded contact
    centers converges to a point $(h,x)\in D$ with $h>g(x)$,
    contrary to the definition of $g$.
    Since
    \begin{equation*}
        R\subset\{x\in\mathbb R^{n-1}:
        d_{\pi_x(\overline U)}(x)\le r\},
    \end{equation*}
    $R_\lambda$ is compact. It is nonempty. If
    $p=(p_1,p')\in\overline U$ has maximal first coordinate, then
    $g(p')=p_1+r=\Lambda(\Omega)+t>0$.

    \medskip
    \noindent\textbf{Part I. Regularity and identification of the
    falling-ball envelope}
    \par\smallskip

    \proofstep{Local identification of the envelope}{step:Gluing}{
        The function $g$ is $C^{1,1}$ on an open neighborhood $W$
        of $R_\lambda$. Its graph $M:=G(W)$ lies in
        $\partial K_t\subseteq D$ and admits a Lipschitz unit
        normal field $\eta$ with
        $\eta\cdot e_1\ge c_0>0$.
    }
    \label{step:f=g}
    Fix $x_0\in R_\lambda$ and put
    $h_0:=g(x_0)$ and $z_0:=G(x_0)$.
    Since $\partial_1F(z_0)\ne0$, the implicit function theorem
    gives a cylinder
    \begin{equation*}
        Q:=(h_0-\delta,h_0+\delta)\times B'_\epsilon(x_0)
        \subset\subset D_a
    \end{equation*}
    and $f\in C^{1,1}(B'_\epsilon(x_0))$ such that
    \begin{equation*}
        \{F=c\}\cap Q
        =\{(f(x),x):x\in B'_\epsilon(x_0)\},
        \qquad f(x_0)=h_0,
        \qquad |f-h_0|<\delta/2.
    \end{equation*}
    The sets $Q_+:=\{(h,x)\in Q:h>f(x)\}$ and
    $Q_-:=\{(h,x)\in Q:h<f(x)\}$ are connected and do not meet
    $\partial K_t$, since $F=c$ on $\partial K_t$.
    Each therefore lies entirely in $\operatorname{int}K_t$
    or entirely in $K_t^c$.
    By \eqref{eq:Berg-envelope}, $z_0+\tau e_1\in Q_+\cap K_t^c$
    for all sufficiently small $\tau>0$, so $Q_+\subset K_t^c$.

    Choose a nearest point $a_0\in\overline\Omega$ to $z_0$.
    Then $|z_0-a_0|=t$ and
    $B_t(a_0)\subset\{d_\Omega<t\}\subset\operatorname{int}K_t$.
    This ball contains points arbitrarily close to $z_0$ that
    do not lie on the graph of $f$. Such points belong to $Q_-$,
    which consequently lies in $\operatorname{int}K_t$.
    The two sides of the graph thus lie on opposite sides of
    $\partial K_t$, and
    \begin{equation*}
        \partial K_t\cap Q
        =\{(f(x),x):x\in B'_\epsilon(x_0)\}.
    \end{equation*}
    In particular, every point of this graph satisfies $d_U=r$.
    After shrinking the base ball, upper semicontinuity gives
    $g(x)<h_0+\delta$. On the other hand,
    $d_U((f(x),x))=r$, so the falling ball cannot pass this height
    and $g(x)\ge f(x)>h_0-\delta$.
    Therefore $G(x)\in\partial K_t\cap Q$ and
    $g(x)=f(x)$ near $x_0$.

    The local representations consequently agree on their overlaps.
    Choose $\epsilon_\star>0$ so that
    $W:=B'_{\epsilon_\star}(R_\lambda)$ has compact closure in this
    regularity region. A finite covering argument gives
    $g\in C^{1,1}(W)$ and a constant $c_0>0$ such that, on
    $M:=G(W)$,
    \begin{equation}\label{eq:Berg-normal-bound}
        \eta(G(x))
        :=\frac{(1,-\nabla g(x))}{\sqrt{1+|\nabla g(x)|^2}},
        \qquad \eta\cdot e_1\ge c_0.
    \end{equation}
    In particular, $G(R_\lambda)$ is compact and
    $M\subset\partial K_t\subseteq D$.

    \proofstep{Contact points and normal projection}
    {step:InteriorProjection}{
        Every $z\in M$ has a unique nearest point
        $P_r(z)=z-r\eta(z)$ in $\overline U$.
        The map $P_r$ embeds $M$ onto a relatively open $C^{1,1}$
        part $\mathcal P$ of $\partial U$, whose outer unit normal
        field satisfies $\nu(P_r(z))=\eta(z)$.
    }
    \label{step:UniContact}
    Let $z\in M$ and let $p\in\overline U$ be a nearest point.
    Since $|w-p|\ge r=|z-p|$ for $w\in M$, tangency gives
    $z-p=\pm r\eta(z)$. The negative sign would imply
    $|z+\tau e_1-p|<r$ for small $\tau>0$, contrary to
    \eqref{eq:Berg-envelope}. Thus $p=z-r\eta(z)$ is unique.

    Choose a nearest point $q\in\overline\Omega$ to $p$. Since
    $d_\Omega(p)=s$, we obtain
    \[
        t=d_\Omega(z)\le |z-q|
        \le |z-p|+|p-q|=r+s=t.
    \]
    Equality in the triangle inequality gives
    $q=z-t\eta(z)\in\partial\Omega$.
    Proposition~\ref{prop:VerlängerungDesTubes}, applied to
    $X=\overline\Omega$, therefore gives an open tube
    \[
        \mathcal T:=N(M\times(0,t)),
        \qquad N(z,\tau):=z-(t-\tau)\eta(z),
    \]
    on which $d_\Omega\in C_{\mathrm{loc}}^{1,1}$, and an embedding
    $P_r:M\to\partial U$. Its image
    \[
        \mathcal P:=P_r(M)
        =\mathcal T\cap\{d_\Omega=s\}
        =\mathcal T\cap\partial U
    \]
    is a relatively open $C^{1,1}$ part of $\partial U$.
    On $\mathcal P$, the outer unit normal field is
    \[
        \nu(p):=s^{-1}\bigl(p-\Pi_{\overline\Omega}(p)\bigr),
        \qquad \nu\in C^{0,1}(\mathcal P;\mathbb S^{n-1}).
    \]
    The same proposition yields $\nu(P_r(z))=\eta(z)$ and
    \begin{equation}\label{eq:Berg-contact-normal}
        \nu(p)\cdot e_1\ge c_0\quad(p\in\mathcal P),
        \qquad P_r^{-1}(p)=p+r\nu(p).
    \end{equation}

    \proofstep{Identification of $D_\lambda$}{step:hitall}{
        We have
        $D_\lambda=G(R_\lambda)=\partial K_t\cap\overline H_\lambda$.
    }
    The moving-plane assumption gives
    $\Omega_H^\mu\subseteq\Omega$ for every $\mu>0$.
    The same inclusion holds for $U$. Indeed, for
    $z\in U\cap H_\mu$, choose $y\in\Omega$ with $|z-y|<s$.
    If $y\in H_\mu$, then $\sigma_\mu(y)\in\Omega$ and
    $|\sigma_\mu(z)-\sigma_\mu(y)|<s$.
    Otherwise $|\sigma_\mu(z)-y|\le |z-y|<s$.
    Thus $U_H^\mu\subseteq U$.

    For $(h,x)\in U$ with $h>0$ and $0\le b<h$, reflection at
    $\mu=(h+b)/2$ gives
    \begin{equation}\label{eq:Berg-vertical-segment}
        (b,x)\in U.
    \end{equation}
    By approximation, $[(0,p'),p]\subset\overline U$ whenever
    $p=(p_1,p')\in\overline U$ and $p_1\ge0$.
    It follows that
    \begin{equation}\label{eq:Berg-distance-monotonicity}
        d_U(h_1,x)\le d_U(h_2,x)
        \qquad(0\le h_1\le h_2).
    \end{equation}
    Indeed, given $p\in\overline U$, use $q=p$ if $p_1\le h_1$
    and $q=(h_1,p')\in\overline U$ otherwise. Then
    $|(h_1,x)-q|\le|(h_2,x)-p|$, and taking the infimum proves
    the claim.

    Let $z=(z_1,x)\in D_\lambda$. Since $d_U(z)=r$, the
    definition of $g$ gives $g(x)\geq z_1\geq0$.
    Suppose that $z_1<g(x)$, and set
    \[
        z^+:=G(x),
        \qquad p:=P_r(z^+)=z^+-r\eta(z^+)\in\partial U.
    \]
    Choose
    \[
        0<\varepsilon<\min\{g(x)-z_1,\,2r\eta(z^+)\cdot e_1\}.
    \]
    Then
    \[
        \begin{aligned}
            d_U(z^+-\varepsilon e_1)^2
            &\leq|r\eta(z^+)-\varepsilon e_1|^2\\
            &=r^2-2r\varepsilon\eta(z^+)\cdot e_1
              +\varepsilon^2<r^2.
        \end{aligned}
    \]
    On the other hand, \eqref{eq:Berg-distance-monotonicity} gives
    \[
        r=d_U(z_1,x)
        \leq d_U(g(x)-\varepsilon,x)<r,
    \]
    a contradiction. Thus $z_1=g(x)$.
    The reverse inclusions follow from
    $G(R_\lambda)\subseteq\partial K_t\cap\overline H_\lambda
    \subseteq D_\lambda$, proving the assertion.

    \medskip
    \noindent\textbf{Part II. Global coverage of
    $\partial U\cap\overline{H_\lambda}$}
    \par\smallskip

    Let $\partial U^+:=\partial U\cap\{x_1>0\}$, and denote its
    connected components by $\Sigma_i^+$.

    \proofstep{Coverage of a connected component}
    {step:component-covering}{
        If $\mathcal P\cap\Sigma_i^+\ne\emptyset$, then
        $\overline{\Sigma_i^+}\subset\mathcal P$ and
        $\nu\cdot e_1\ge c_0$ on $\overline{\Sigma_i^+}$.
    }
    By Step~\ref{step:InteriorProjection}, $\mathcal P$ is open in
    $\partial U$. Thus $\mathcal P\cap\Sigma_i^+$ is relatively
    open in $\Sigma_i^+$.

    Let $p_k\in\mathcal P\cap\Sigma_i^+$ converge to
    $p\in\overline{\Sigma_i^+}$. By \eqref{eq:Berg-contact-normal},
    \[
        z_k:=P_r^{-1}(p_k)=p_k+r\nu(p_k)\in D_\lambda,
        \qquad (z_k)_1\ge rc_0.
    \]
    Since $D_\lambda=G(R_\lambda)$ is compact, a subsequence
    converges to $z\in D_\lambda\subset M$.
    Continuity of $P_r$ gives $p=P_r(z)\in\mathcal P$.
    Hence $\mathcal P\cap\Sigma_i^+$ is also relatively closed in
    $\Sigma_i^+$ and equals $\Sigma_i^+$ by connectedness.
    The same argument includes its closure, where
    $\nu\cdot e_1\ge c_0$ by \eqref{eq:Berg-contact-normal}.
    Finally, connected coordinate neighborhoods in the $C^{1,1}$
    part $\mathcal P\cap H_\lambda$ show that the covered component
    $\Sigma_i^+$ is open in $\partial U$.

    \proofstep{Graph representation of a covered component}
    {step:componentGraph}{
        If $\overline{\Sigma_i^+}\subset\mathcal P$ and
        $E_i:=\pi_x(\Sigma_i^+)$, then there exists
        $g_0\in C^{1,1}(\overline E_i)$ such that, with
        $G_0(x):=(g_0(x),x)$,
        \[
            \overline{\Sigma_i^+}=G_0(\overline E_i)
            =\partial U\cap
            \bigl([0,\infty)\times\overline E_i\bigr).
        \]
        The function $g_0$ extends to a $C^{1,1}$ function on an
        open neighborhood of $\overline E_i$, with $g_0>0$ on
        $E_i$ and $g_0=0$ on $\partial E_i$.
    }
    \label{step:geomMaxP}
    By Step~\ref{step:InteriorProjection}, $d_\Omega$ is locally
    $C^{1,1}$ on the open tube $\mathcal T$, which contains
    $\overline{\Sigma_i^+}$. Theorem~4.8(3), (5)
    in~\cite{6fe0bdee-acb9-3218-a361-f3d025305446} gives
    \begin{equation}\label{eq:Berg-distance-normal}
        \pi_1(\nabla d_\Omega(p))
        =s^{-1}\bigl(p-\Pi_{\overline\Omega}(p)\bigr)\cdot e_1
        =\nu(p)\cdot e_1\ge c_0,
        \qquad p\in\overline{\Sigma_i^+}.
    \end{equation}
    The implicit function theorem applied to $d_\Omega-s$
    therefore gives local $C^{1,1}$ graph representations near
    $\overline{\Sigma_i^+}$.

    To prove uniqueness on each vertical fiber, let
    $p\in\overline{\Sigma_i^+}$ and
    $q\in\partial U\cap\{x_1\ge0\}$ satisfy $q'=p'$.
    If $q_1>p_1$, then $p+\epsilon e_1\notin\overline U$ for small
    $\epsilon>0$, contradicting the closed vertical segment below
    $q$.
    If $0\le q_1<p_1$, choose $\epsilon>0$ so small that
    $w:=p-\epsilon e_1\in U$ and $w_1>q_1$.
    Then \eqref{eq:Berg-vertical-segment} gives $q\in U$, again
    a contradiction. Thus $q=p$.

    The projection is therefore injective on the compact set
    $\overline{\Sigma_i^+}$ and on some relatively open
    neighborhood of it in $\mathcal P$. Indeed, otherwise pairs
    of distinct points with the same projection could converge
    to this compact set. Their limits would coincide,
    contradicting local graphicality.
    The local graphs thus define a single $C^{1,1}$ function on
    an open neighborhood of $\overline E_i$. Restricting it gives
    $g_0$ and the asserted identities. Moreover,
    $g_0>0$ on $E_i$ and $g_0=0$ on $\partial E_i$, since a
    positive boundary value would give an interior point of $E_i$.

    For $x\in\overline E_i$ and $\mu\in[0,r]$, set
    $\nu_{g_0}(x):=\nu(G_0(x))$ and define
    \[
        \Psi_\mu(x):=G_0(x)+\mu\nu_{g_0}(x),
        \qquad
        T_\mu(x):=\pi_x(\Psi_\mu(x))
        =x-\mu\frac{\nabla g_0(x)}
        {\sqrt{1+|\nabla g_0(x)|^2}}.
    \]
    We have $\Psi_r=P_r^{-1}\circ G_0$ with image in $M$.
    Since $\pi_x$ is injective on $M$, the map $T_r$ is injective.
    Compactness of $\overline E_i$ therefore makes $T_r$ a
    homeomorphism onto its image.

    \proofstep{Stability in the offset parameter}{step:stability}{
        If $\mu_0\in(0,r]$, $x_0\in E_i$, and
        $T_{\mu_0}(x_0)=z$, then
        \[
            z\in T_\mu(E_i)
            \qquad
            \text{for all }
            \mu\in[\mu_0-\delta,\mu_0+\delta]\cap[0,r]
        \]
        for some $\delta>0$.
    }
    Set
    \begin{equation*}
        M_\mu:=\{p+\mu\nu(p):p\in\mathcal P\},
        \qquad \mu\in[0,r].
    \end{equation*}
    For $0\le\mu<r$, these are the slices
    $N(M\times\{s+\mu\})$ of the tube from
    Step~\ref{step:InteriorProjection}, while $M_r=M$.
    Proposition~\ref{prop:VerlängerungDesTubes} and
    Step~\ref{step:Gluing} therefore show that all $M_\mu$ are
    $C^{1,1}$ hypersurfaces. The corresponding slice maps
    \[
        P_\mu:M_\mu\to\mathcal P,
        \qquad P_\mu(p+\mu\nu(p)):=p,
    \]
    are homeomorphisms.
    On the open tube $\bigcup_{0<\mu<r}M_\mu$, we have
    $d_U=d_\Omega-s\in C_{\mathrm{loc}}^{1,1}$.
    By Theorem~4.8(3), (5)
    in~\cite{6fe0bdee-acb9-3218-a361-f3d025305446}, for
    $0<\mu_0<r$,
    \begin{equation*}
        \pi_1(\nabla d_U(q))
        =\pi_1(\nabla d_\Omega(q))
        =\frac{q-P_{\mu_0}(q)}{\mu_0}\cdot e_1
        =\nu(P_{\mu_0}(q))\cdot e_1\ge c_0,
        \qquad q\in M_{\mu_0}.
    \end{equation*}
    The implicit function theorem applied to $d_U-\mu_0$ gives
    a local graph near $q_0:=\Psi_{\mu_0}(x_0)$.
    At $\mu_0=r$, use the graph $M_r=M$ from
    Step~\ref{step:Gluing}.
    Since $\Psi_{\mu_0}(E_i)$ is relatively open in $M_{\mu_0}$,
    we may choose $\rho>0$ and
    \begin{equation*}
        G_{\mu_0}(\xi):=(g_{\mu_0}(\xi),\xi),
        \qquad \xi\in B'_{2\rho}(z),
    \end{equation*}
    with $g_{\mu_0}\in C^{1,1}(B'_{2\rho}(z))$ and image contained
    in $\Psi_{\mu_0}(E_i)$. Set
    \begin{equation*}
        V:=\pi_x\bigl(
        P_{\mu_0}(G_{\mu_0}(B'_{2\rho}(z)))
        \bigr)\subset E_i.
    \end{equation*}
    Since $P_{\mu_0}$ and $\pi_x|_{\Sigma_i^+}$ are homeomorphisms,
    $V$ is open. The map
    \begin{equation*}
        \psi:=T_{\mu_0}|_V:V\to B'_{2\rho}(z),
        \qquad
        \psi^{-1}
        =\pi_x\circ P_{\mu_0}\circ G_{\mu_0},
    \end{equation*}
    is a homeomorphism. Normal transport gives
    \begin{equation*}
        T_{\mu_0+\tau}\circ\psi^{-1}(\xi)=\xi+\tau w(\xi),
        \qquad
        w=-\varphi\circ\nabla g_{\mu_0},
        \qquad
        \varphi(v):=\frac{v}{\sqrt{1+|v|^2}},
    \end{equation*}
    whenever $\mu_0+\tau\in[0,r]$.
    Since $\|D\varphi(v)\|\le1$, the map $\varphi$ is
    $1$-Lipschitz. The gradient $\nabla g_{\mu_0}$ is Lipschitz
    on $\overline B'_\rho(z)$. Hence their composition $w$ is
    Lipschitz there, and $|w|\le1$.

    Choose $\delta>0$ with $\delta<\rho$ and
    $\delta\operatorname{Lip}(w)<1$.
    For $|\tau|\le\delta$, the map
    \begin{equation*}
        \xi\longmapsto z-\tau w(\xi)
    \end{equation*}
    is a contraction of $\overline B'_\rho(z)$ into itself.
    By the Banach fixed point theorem, its fixed point satisfies
    $T_{\mu_0+\tau}(\psi^{-1}(\xi))=z$, proving the assertion
    for all admissible $\tau$.

    \proofstep{First contact under normal deformation}{step:sweepout}{
        We have
        \[
            T_r(E_i)
            \subset E_i\cup
            \bigcup_{0\le\mu<r}T_\mu(\partial E_i).
        \]
    }
    Let $y\in T_r(E_i)\setminus E_i$, and set
    \begin{equation*}
        A_y:=\{\mu\in[0,r]:y\in T_\mu(E_i)\},
        \qquad \mu_0:=\inf A_y.
    \end{equation*}
    Since $r\in A_y$, this is well defined, and
    Step~\ref{step:stability} gives $\mu_0<r$.
    Choose $\mu_k\in A_y$ with $\mu_k\to\mu_0$ and
    $x_k\in E_i$ with $T_{\mu_k}(x_k)=y$.
    After passing to a subsequence, $x_k\to x\in\overline E_i$
    and $T_{\mu_0}(x)=y$.
    If $\mu_0>0$ and $x\in E_i$, Step~\ref{step:stability}
    contradicts the definition of $\mu_0$.
    If $\mu_0=0$, then $x=y\notin E_i$.
    Thus in either case $x\in\partial E_i$, which proves
    the assertion.

    \proofstep{Exclusion of collisions}{step:exclusion}{
        For every covered component,
        \[
            T_r(\overline E_i)\cap
            \pi_x\bigl(
            (\partial U\cap\overline H_\lambda)
            \setminus\overline{\Sigma_i^+}
            \bigr)=\emptyset.
        \]
    }
    By Step~\ref{step:sweepout},
    \begin{equation*}
        T_r(\overline E_i)\setminus\overline E_i
        \subset\bigcup_{0<\mu\le r}T_\mu(\partial E_i).
    \end{equation*}
    Suppose that
    $p\in(\partial U\cap\overline H_\lambda)
    \setminus\overline{\Sigma_i^+}$
    satisfies $p'\in T_r(\overline E_i)$.
    Step~\ref{step:componentGraph} gives
    $p'\notin\overline E_i$.
    Thus $p'=T_\mu(x)$ for some $x\in\partial E_i$ and
    $0<\mu\le r$.
    The vertical segment property gives
    $q_0:=(0,p')\in\overline U$.
    Since $g_0(x)=0$,
    \begin{equation*}
        \Psi_r(x)=(0,x)+r\nu_{g_0}(x)\in D_\lambda.
    \end{equation*}
    Moreover, $\nabla g_0(x)\ne0$, since otherwise
    $p'=T_\mu(x)=x\in\overline E_i$.
    Consequently,
    \begin{equation*}
        |\Psi_r(x)-q_0|^2
        =\frac{r^2+(r-\mu)^2|\nabla g_0(x)|^2}
        {1+|\nabla g_0(x)|^2}<r^2.
    \end{equation*}
    This contradicts $d_U(\Psi_r(x))=r$ and
    $q_0\in\overline U$.

    \proofstep{Global coverage}{step:complete}{
        The map $P_r:D_\lambda\to\partial U$ is an embedding
        whose image contains $\partial U\cap\overline H_\lambda$.
        This cap is a $C^{1,1}$ graph up to the plane, and
        $\nu\cdot e_1\ge c_0$ there.
    }
    Let $p\in\partial U$ with $p_1\ge0$.
    The falling ball above $p'$ cannot pass the height $p_1+r$,
    since $p\in\overline B_r(p+re_1)\cap\overline U$.
    Thus $g(p')\ge p_1+r$.
    If equality holds, then $p$ is the unique nearest point to
    $G(p')=p+re_1$ and hence belongs to $\mathcal P$.
    Otherwise the contact point $q=P_r(G(p'))$ satisfies
    \begin{equation*}
        q_1\ge g(p')-r>p_1\ge0.
    \end{equation*}
    Thus $q\in\Sigma_i^+$ for a covered component, and
    $G(p')=q+r\nu(q)$ gives $p'\in T_r(E_i)$.
    Step~\ref{step:exclusion} forces
    $p\in\overline{\Sigma_i^+}\subset\mathcal P$.

    It follows that $\nu(p)\cdot e_1\ge c_0$ on the full closed cap
    $\partial U\cap\overline H_\lambda$.
    The cap lies in the relatively open $C^{1,1}$ part $\mathcal P$
    of $\partial U$, and $d_\Omega$ is locally $C^{1,1}$ on
    $\mathcal T$. As in \eqref{eq:Berg-distance-normal},
    \begin{equation*}
        \pi_1(\nabla d_\Omega(p))
        =\nu(p)\cdot e_1\ge c_0.
    \end{equation*}
    The implicit function theorem applied to $d_\Omega-s$ gives
    local $C^{1,1}$ graphs. The fiber argument and compactness
    argument in Step~\ref{step:componentGraph} then give a single
    graph for the full cap, with regularity up to the plane.
    Furthermore, for every point $p$ of the cap,
    \begin{equation*}
        P_r^{-1}(p)=p+r\nu(p)\in D_\lambda,
        \qquad (p+r\nu(p))_1\ge rc_0>0.
    \end{equation*}
    Taking $\mathcal V:=\mathcal P$ and using
    Step~\ref{step:hitall} and \eqref{eq:Berg-normal-bound}
    proves all asserted graph and normal properties.
    In particular, a non-transversal reflection contact for $U$
    cannot occur in $\overline H_\lambda$.
\end{proof}

\section{Quantitative stability on the outer normal image}
\label{sec:quantitative-stability}

We now consider the fractional problem from
Section~\ref{subsec:nonlocal-operators}, with a fixed $s\in(0,1)$.
The estimate below is a quantitative counterpart of
Theorem~\ref{thm:I-TorsionLinear} under stronger boundary regularity.
For $C^2$ boundaries, a local calculation at a non-transversal
contact supplies the tangent direction needed on the normal image.

For a bounded open set $\Omega$, define
\begin{equation}\label{eq:quant-asymmetry}
    \rho(\Omega):=\inf\bigl\{R-r:
    0<r\leq R,\ B_r(x)\subseteq\Omega\subseteq B_R(x)
    \text{ for some }x\in\Omega\bigr\}.
\end{equation}
Writing $u_\phi:=\phi\ast u$, we measure its variation on the
outer normal image by
\begin{equation}\label{eq:quant-deficit}
    [u_\phi]_{\mathcal N_t}
    :=\sup_{\substack{x,y\in\mathcal N_t(\overline\Omega)\\x\ne y}}
    \frac{|u_\phi(x)-u_\phi(y)|}{|x-y|}.
\end{equation}

We use the uniform boundary class from
\cite[Definition~6.2]{dipierro2023quantitativestabilityoverdeterminednonlocal}
in centered coordinates. For $\alpha>1$ and $M,\rho>0$, write
$\partial\Omega\in C^\alpha_{M,\rho}$ if at every
$x\in\partial\Omega$, after identifying $\nu(x)^\perp$ with
$\mathbb R^{n-1}$, there is $\psi_x\in C^\alpha(B'_\rho(0))$ with
\begin{equation}\label{defi:GlmHölderS}
    \begin{gathered}
        \|\psi_x\|_{C^\alpha(B'_\rho(0))}\leq M,
        \qquad \psi_x(0)=0,
        \qquad \nabla\psi_x(0)=0,\\
        \Omega\cap B_\rho(x)
        =\bigl\{y\in B_\rho(x):
        (y-x)\cdot\nu(x)
        <\psi_x\bigl(\operatorname{pr}_{\nu(x)^\perp}(y-x)\bigr)\bigr\}.
    \end{gathered}
\end{equation}
Here $B'_\rho(0)$ is the ball in $\mathbb R^{n-1}$, and
$\operatorname{pr}_{\nu(x)^\perp}$ is the orthogonal projection.
For integer $\alpha$, $C^\alpha$ means $C^{\alpha-1,1}$ in this
boundary class.

\begin{theorem}\label{thm:VerbesserteQuant}
    Let $\Omega\subset\mathbb R^n$ be a bounded open set with
    $\partial\Omega\in C^\alpha_{M,\rho}\cap C^2$, where
    $\alpha>1$, $M>0$, and $\rho\in(0,1/4)$.
    Let $t>0$ satisfy
    \[
        d_0:=\operatorname{dist}
        \bigl(\mathcal N_t(\overline\Omega),\overline\Omega\bigr)>0.
    \]
    Let $\phi\in C^1(\mathbb R^n\setminus\{0\})$ be radial, with
    $\phi(z)=\widetilde\phi(|z|)$, and suppose that
    \[
        m_0:=\min_{a\in[d_0,\operatorname{diam}(\Omega)+t]}
        |\widetilde\phi'(a)|>0.
    \]
    If $u\in\mathcal D(\Omega)\cap L^\infty(\mathbb R^n)$ is a positive
    weak solution of \eqref{eq:JPDE} with $I=(-\Delta)^s$ and
    right-hand side $f(u)$, where
    $f\in C^{0,1}_{\mathrm{loc}}([0,\infty))$ and $f(0)\geq0$, then
    \begin{equation}\label{eq:quant-stability}
        \rho(\Omega)\leq\widetilde C
        [u_\phi]_{\mathcal N_t}^{\frac{1}{s+1+\alpha^{-1}}}.
    \end{equation}
    The constant $\widetilde C>0$ depends only on
    \[
        n,s,t,\alpha,M,\rho,m_0,\operatorname{diam}(\Omega),
        \mathfrak r_\Omega,L_f,\|u\|_{L_s(\mathbb R^n)},
    \]
    with the notation of \eqref{eq:quant-norms}--\eqref{eq:C-prime}.
\end{theorem}

The separation condition makes $u_\phi$ a $C^1$ function in a
neighborhood of $\mathcal N_t(\overline\Omega)$ and ensures that
\begin{equation}\label{eq:quant-radius-range}
    d_0\leq|y-z|\leq\operatorname{diam}(\Omega)+t
    \qquad
    \bigl(y\in\mathcal N_t(\overline\Omega),\ z\in\overline\Omega\bigr).
\end{equation}
On this interval, $m_0>0$ forces $\widetilde\phi'$ to have a
fixed sign.

\subsection{Estimates at the critical position}
We retain the moving-plane notation of
Definition~\ref{defi:movingPlanes}.
In this section, the contact alternatives are applied directly
to the $C^2$ boundary $\partial\Omega$.
At the critical height, there is an \emph{interior touching point}
or a \emph{non-transversal intersection point}, see
\cite[Section~5.2]{fraenkel2000maximum}.

\begin{lemma}\label{lem:e_1RichtungErz}
    Let $\Omega\subset\mathbb R^n$ be a bounded open set with $C^2$
    boundary, and let $T_\star$ be the critical hyperplane for the
    moving-plane direction $e_1$. Suppose that
    $x_\star\in T_\star\cap\partial\Omega\cap\partial\Omega^\star$
    is a non-transversal intersection point, so that
    $\nu(x_\star)\cdot e_1=0$.
    Then, for every $t>0$, there exist $\varepsilon>0$ and a curve
    $\gamma\in C^1((-\varepsilon,\varepsilon);\mathbb R^n)$ with
    values in $\mathcal N_t(\overline\Omega)$ such that
    \[
        \gamma(0)=x_\star+t\nu(x_\star),
        \qquad \dot\gamma(0)=e_1.
    \]
\end{lemma}

\begin{proof}
    Choose coordinates such that $x_\star=0$, $\lambda_\star=0$, and
    $\nu(0)=e_n$, while preserving the moving-plane direction $e_1$.
    There are $\delta,h>0$ and a function
    $\psi\in C^2(B'_\delta(0))$, with $\psi(0)=0$ and
    $\nabla\psi(0)=0$, such that, in the cylinder
    $C:=B'_\delta(0)\times(-h,h)$,
    \[
        C\cap\Omega=\{(z',z_n)\in C:z_n<\psi(z')\},
        \qquad
        C\cap\partial\Omega=\{(z',\psi(z')):z'\in B'_\delta(0)\}.
    \]
    We first show that
    \[
        \partial_{11}\psi(0)\leq0,
        \qquad
        \partial_{1j}\psi(0)=0
        \quad\text{for }j=2,\ldots,n-1.
    \]
    The moving-plane inclusions at and above the critical height give
    \begin{equation}\label{eq:movingplaneMonotonie}
        \psi(z_1,z'')\leq\psi(2\lambda-z_1,z'')
        \qquad\text{if }(z_1,z'')\in B'_\delta(0)
        \text{ and }0\leq\lambda<z_1.
    \end{equation}
    The reflected point remains in $B'_\delta(0)$ because
    $|2\lambda-z_1|\leq|z_1|$.
    Taking $z'=ae_1$ and $\lambda=a/2$ in
    \eqref{eq:movingplaneMonotonie}, Taylor's formula yields
    \[
        \tfrac12a^2\partial_{11}\psi(0)+o(a^2)
        =\psi(ae_1)\leq\psi(0)=0
        \qquad\text{as }a\downarrow0.
    \]
    Hence $\partial_{11}\psi(0)\leq0$.
    For $j=2,\ldots,n-1$, applying
    \eqref{eq:movingplaneMonotonie} with $\lambda=0$ at
    $ae_1\pm ae_j$ gives
    \[
        0\leq\psi(-ae_1\pm ae_j)-\psi(ae_1\pm ae_j)
        =\mp2a^2\partial_{1j}\psi(0)+o(a^2).
    \]
    Dividing by $a^2$ and letting $a\downarrow0$ for both choices of
    sign proves $\partial_{1j}\psi(0)=0$.

    Write $q(z'):=(z',\psi(z'))$ and
    \[
        \nu_\psi(z'):=\nu(q(z'))
        =\frac{(-\nabla\psi(z'),1)}{\sqrt{1+|\nabla\psi(z')|^2}}.
    \]
    Since $\nabla\psi(0)=0$, direct differentiation gives
    \[
        \partial_1\nu_\psi(0)
        =-\sum_{j=1}^{n-1}\partial_{1j}\psi(0)e_j
        =-\partial_{11}\psi(0)e_1.
    \]
    Set $\tau:=(1-t\partial_{11}\psi(0))^{-1}>0$ and define
    \[
        \gamma(\theta):=q(\tau\theta e_1)
        +t\nu_\psi(\tau\theta e_1)
        \qquad\text{for }|\theta|<\varepsilon,
    \]
    where $\varepsilon>0$ is sufficiently small.
    Then $\gamma$ is $C^1$ and takes values in
    $\mathcal N_t(\overline\Omega)$, with
    \[
        \gamma(0)=t\nu(0),
        \qquad
        \dot\gamma(0)
        =\tau\bigl(1-t\partial_{11}\psi(0)\bigr)e_1=e_1.
    \]
\end{proof}

\begin{lemma}\label{lem:UdistNt}
    Let $\Omega\subset\mathbb R^n$ be a bounded open set with $C^2$
    boundary, and let $u\in\mathcal D(\Omega)\cap L^\infty(\mathbb R^n)$
    be a positive weak solution of \eqref{eq:JPDE} with $I=(-\Delta)^s$
    and right-hand side $f(u)$, where
    $f\in C^{0,1}_{\mathrm{loc}}([0,\infty))$.
    Assume that $t,\phi,d_0,m_0$ satisfy the hypotheses of
    Theorem~\ref{thm:VerbesserteQuant}.
    Then, in every moving-plane direction,
    \begin{equation}\label{eq:quant-weighted-defect}
        \int_{\Omega\setminus\Omega^\star}
        d_{T_\star}(z)u(z)\,dz
        \leq\frac{\operatorname{diam}(\Omega)+t}{m_0}
        [u_\phi]_{\mathcal N_t}.
    \end{equation}
\end{lemma}

\begin{proof}
    The argument closely follows the proof of
    \cite[Lemma~4.1]{Gatti_2026}, with adaptations to the full outer
    normal image and the general radial kernel $\phi$.
    After a rotation and a translation, assume that $e=e_1$ and
    $\lambda_\star=0$. Replacing $\phi$ by $-\phi$ if necessary,
    assume also that $\widetilde\phi'\geq m_0$ on
    $[d_0,\operatorname{diam}(\Omega)+t]$.
    Set $C:=(\operatorname{diam}(\Omega)+t)/m_0$.
    The argument in \cite[proof of Theorem~1.2]{Gatti_2026} gives
    \[
        v_\lambda:=u-u\circ\sigma_\lambda\geq0
        \qquad\text{in }\Omega_H^\lambda
        \quad\text{for }\lambda\in[0,\Lambda(\Omega)).
    \]
    As in \eqref{eq:MengenZerlegung}, up to the null set
    $\Omega\cap T_\star$ we have
    \[
        \Omega=(\Omega_\star\ \dot\cup\ \Omega_H^\star)
        \ \dot\cup\ (\Omega\setminus\Omega^\star),
        \qquad
        \Omega\setminus\Omega^\star\subset H^\star.
    \]

    \medskip
    \noindent\emph{Case 1. Interior touching.}
    Let $x_\star\in\partial\Omega\cap\partial\Omega^\star\cap H^\star$
    be an interior touching point, and put
    $\xi:=\sigma_\star(x_\star)$.
    The moving-plane inclusions imply $\nu(\xi)\cdot e_1\geq0$.
    Indeed, otherwise $\xi+he_1\in\Omega$ for small $h>0$,
    whereas its reflection across $T_{\xi_1+h/2}$ is the boundary
    point $\xi$.
    Tangency gives
    $\nu(x_\star)=\nu(\xi)-2(\nu(\xi)\cdot e_1)e_1$.
    Thus
    \[
        \begin{aligned}
            y_\star&:=x_\star+t\nu(x_\star)
            \in\mathcal N_t(\overline\Omega)\cap H^\star,\\
            \sigma_\star(y_\star)&=\xi+t\nu(\xi)
            \in\mathcal N_t(\overline\Omega)\cap H_\star.
        \end{aligned}
    \]
    With
    \[
        \Delta(z):=\phi(y_\star-z)
        -\phi(\sigma_\star(y_\star)-z),
    \]
    the same pairing as in \eqref{eq:I_1} and \eqref{eq:I_2} yields
    \begin{equation}\label{eq:I_1I_2ungl}
        \begin{aligned}
            u_\phi(y_\star)-u_\phi(\sigma_\star(y_\star))
            &=\int_{\Omega\setminus\Omega^\star}
            u(z)\Delta(z)\,dz
            +\int_{\Omega_H^\star}v_\star(z)\Delta(z)\,dz\\
            &\leq\int_{\Omega\setminus\Omega^\star}
            u(z)\Delta(z)\,dz.
        \end{aligned}
    \end{equation}
    Here $\Delta<0$ on $\Omega\cap H^\star$ by radial monotonicity.
    For $z\in\Omega\setminus\Omega^\star$, the squared-distance identity
    \[
        |\sigma_\star(y_\star)-z|^2-|y_\star-z|^2
        =2|\sigma_\star(y_\star)-y_\star|\,d_{T_\star}(z)
    \]
    and \eqref{eq:quant-radius-range} give
    \[
        \begin{aligned}
            \Delta(z)
            &=-\int_{|y_\star-z|^2}^{|\sigma_\star(y_\star)-z|^2}
            \frac{\widetilde\phi'(\sqrt\eta)}{2\sqrt\eta}\,d\eta\\
            &\leq-\frac{|\sigma_\star(y_\star)-y_\star|}{C}
            \,d_{T_\star}(z).
        \end{aligned}
    \]
    Consequently, \eqref{eq:I_1I_2ungl} implies
    \[
        \begin{aligned}
            \int_{\Omega\setminus\Omega^\star}
            d_{T_\star}(z)u(z)\,dz
            &\leq C\,
            \frac{u_\phi(\sigma_\star(y_\star))-u_\phi(y_\star)}
            {|\sigma_\star(y_\star)-y_\star|}\\
            &\leq C[u_\phi]_{\mathcal N_t}.
        \end{aligned}
    \]

    \medskip
    \noindent\emph{Case 2. Non-transversal intersection.}
    Let $x_\star\in T_\star\cap\partial\Omega\cap\partial\Omega^\star$
    be a non-transversal intersection point.
    Then $y_\star:=x_\star+t\nu(x_\star)$ belongs to
    $\mathcal N_t(\overline\Omega)\cap T_\star$.
    Differentiation under the integral and pairing reflected points
    as in \eqref{eq:ZerlegungVonPartial1} give
    \[
        \begin{aligned}
            \partial_1u_\phi(y_\star)
            &=\int_{\Omega_H^\star}
            \widetilde\phi'(|y_\star-z|)v_\star(z)
            \frac{-z_1}{|y_\star-z|}\,dz\\
            &\quad+\int_{\Omega\setminus\Omega^\star}
            \widetilde\phi'(|y_\star-z|)u(z)
            \frac{-z_1}{|y_\star-z|}\,dz\\
            &\geq\frac1C\int_{\Omega\setminus\Omega^\star}
            d_{T_\star}(z)u(z)\,dz.
        \end{aligned}
    \]
    Both integrals are nonnegative, since
    $-z_1=d_{T_\star}(z)>0$ on their domains of integration.
    By Lemma~\ref{lem:e_1RichtungErz}, there is a $C^1$ curve
    $\gamma$ in the normal image with
    $\gamma(0)=y_\star$ and $\dot\gamma(0)=e_1$. Hence
    \[
        \begin{aligned}
            |\partial_1u_\phi(y_\star)|
            &=\lim_{\theta\to0}
            \frac{|u_\phi(\gamma(\theta))-u_\phi(y_\star)|}{|\theta|}\\
            &\leq [u_\phi]_{\mathcal N_t}
            \lim_{\theta\to0}
            \frac{|\gamma(\theta)-y_\star|}{|\theta|}
            =[u_\phi]_{\mathcal N_t}.
        \end{aligned}
    \]
    Combining the last two estimates proves the assertion.
\end{proof}

\subsection{From reflection estimates to stability}
If $\partial\Omega\in C^\alpha_{M,\rho}$, with
$\alpha>1$ and $\rho\in(0,1/4)$, and
\[
    B_{\rho_i}(0)\subseteq\Omega\subseteq B_{\rho_e}(0),
    \qquad\tfrac12\leq\rho_i\leq\rho_e\leq2,
    \qquad |\lambda_\star|\leq\tfrac18,
\]
then \cite[Theorem~6.3]
{dipierro2023quantitativestabilityoverdeterminednonlocal} gives
\begin{equation}\label{eq:quant-strip}
    \bigl|\{x\in\Omega\triangle\Omega^\star:
    d_{T_\star}(x)\leq\beta\}\bigr|
    \leq C\beta(\rho_e-\rho_i)^{1-1/\alpha}
    \qquad\text{for }0<\beta\leq\tfrac14,
\end{equation}
where $C$ depends only on $n,M,\rho,\alpha$.

For the second estimate, assume that the critical coordinate
hyperplanes are $\{x_i=0\}$.
Let $\mathcal E\geq0$ be a uniform bound for the reflection errors,
so that
\[
    |\Omega\triangle\Omega^{\lambda_\star(e)}|
    \leq\mathcal E
    \qquad\text{for every }e\in\mathbb S^{n-1},
\]
and assume that $n\mathcal E\leq|\Omega|$.
The geometric argument in
\cite[proof of Proposition~4.5]
{dipierro2023quantitativestabilityoverdeterminednonlocal}
then gives
\begin{equation}\label{eq:quant-plane-control}
    \sup_{e\in\mathbb S^{n-1}}|\lambda_\star(e)|
    \leq
    \frac{C(n)\operatorname{diam}(\Omega)}{|\Omega|}
    \mathcal E.
\end{equation}

\begin{proposition}\label{prop:VerbesserteQuantKontrolle1}
    Assume the hypotheses of Lemma~\ref{lem:UdistNt}, with $f(0)\geq0$.
    Suppose also that $\partial\Omega\in C^\alpha_{M,\rho}$,
    $\alpha>1$, $\rho\in(0,1/4)$, and
    \[
        B_{\rho_i}(0)\subseteq\Omega\subseteq B_{\rho_e}(0),
        \qquad\tfrac12\leq\rho_i\leq\rho_e\leq2,
        \qquad |\lambda_\star|\leq\tfrac18.
    \]
    Set $\delta:=\rho_e-\rho_i$ and assume
    \begin{equation}\label{eq:radialCutoff}
        \delta\geq
        4^{\frac{\alpha(s+2)}{(\alpha-1)(s+1)}}
        [u_\phi]_{\mathcal N_t}^{\frac{\alpha}{(\alpha-1)(s+1)}}.
    \end{equation}
    Then
    \begin{equation}\label{eq:quant-reflection-error}
        |\Omega\triangle\Omega^\star|
        \leq\widetilde C_*
        \delta^{\frac{\alpha-1}{\alpha(s+2)}}
        [u_\phi]_{\mathcal N_t}^{\frac1{s+2}},
    \end{equation}
    where $\widetilde C_*>0$ depends only on the parameters listed
    in Theorem~\ref{thm:VerbesserteQuant}.
\end{proposition}

\begin{proof}
    We follow the proof of
    \cite[Proposition~6.7]{dipierro2023quantitativestabilityoverdeterminednonlocal}.
    Set
    \[
        \varepsilon:=[u_\phi]_{\mathcal N_t},
        \qquad
        a:=1-\frac1\alpha.
    \]
    Lemma~\ref{lem:UdistNt} and \eqref{eq:UballEstimate2} give
    \[
        \int_{\Omega\setminus\Omega^\star}
        d_{T_\star}(x)d_{\partial\Omega}(x)^s\,dx
        \leq
        \frac{\operatorname{diam}(\Omega)+t}
        {m_0C'\mathfrak r_\Omega^s}\,\varepsilon.
    \]
    If $\varepsilon=0$, the weight is positive almost everywhere
    on $\Omega\setminus\Omega^\star$, so
    $|\Omega\setminus\Omega^\star|=0$ and the assertion follows.
    We may therefore assume that $\varepsilon>0$.
    By \eqref{eq:radialCutoff}, this also implies $\delta>0$.

    We use the boundary layer estimate from the proof of
    \cite[Proposition~4.4]{dipierro2023quantitativestabilityoverdeterminednonlocal},
    \[
        \bigl|\{x\in\Omega:d_{\partial\Omega}(x)\leq h\}\bigr|
        \leq\frac{2n|\Omega|}{\mathfrak r_\Omega}\,h
        \qquad\text{for every }h>0.
    \]
    Let $\gamma>0$ and $0<\beta\leq1/4$.
    We split $\Omega\setminus\Omega^\star$ according to whether
    $d_{T_\star}d_{\partial\Omega}^s>\gamma$.
    On the remaining part, either $d_{T_\star}\leq\beta$ or
    $d_{\partial\Omega}\leq(\gamma/\beta)^{1/s}$.
    Chebyshev's inequality therefore gives
    \[
        \begin{aligned}
            |\Omega\setminus\Omega^\star|
            &\leq
            \frac1\gamma
            \int_{\Omega\setminus\Omega^\star}
            d_{T_\star}(x)d_{\partial\Omega}(x)^s\,dx\\
            &\quad+
            \bigl|\{x\in\Omega\triangle\Omega^\star:
            d_{T_\star}(x)\leq\beta\}\bigr|\\
            &\quad+
            \bigl|\{x\in\Omega:
            d_{\partial\Omega}(x)\leq(\gamma/\beta)^{1/s}\}\bigr|.
        \end{aligned}
    \]
    Applying the integral bound, \eqref{eq:quant-strip}, and the
    boundary layer estimate to these three terms, respectively,
    we obtain
    \[
        \frac12|\Omega\triangle\Omega^\star|
        =|\Omega\setminus\Omega^\star|
        \leq C\left(
        \frac{\varepsilon}{\gamma}
        +\delta^a\beta
        +\left(\frac{\gamma}{\beta}\right)^{1/s}
        \right).
    \]

    We balance the three terms by choosing
    \[
        \beta
        :=\varepsilon^{\frac1{s+2}}
        \delta^{-\frac{a(s+1)}{s+2}},
        \qquad
        \gamma
        :=\varepsilon^{\frac{s+1}{s+2}}
        \delta^{-\frac{a}{s+2}}.
    \]
    Condition \eqref{eq:radialCutoff} implies
    $\delta^{a(s+1)}\geq4^{s+2}\varepsilon$, so
    \[
        \beta^{s+2}
        =\frac{\varepsilon}{\delta^{a(s+1)}}
        \leq4^{-(s+2)}.
    \]
    Thus $\beta\leq1/4$ and
    \[
        \frac{\varepsilon}{\gamma}
        =\delta^a\beta
        =\left(\frac{\gamma}{\beta}\right)^{1/s}
        =\delta^{a/(s+2)}\varepsilon^{1/(s+2)}.
    \]
    Substituting these identities gives
    \[
        |\Omega\triangle\Omega^\star|
        \leq
        6C\,\delta^{\frac{\alpha-1}{\alpha(s+2)}}
        [u_\phi]_{\mathcal N_t}^{\frac1{s+2}}.
    \]
    The assertion follows with $\widetilde C_*:=6C$.
\end{proof}

\begin{proof}[Proof of Theorem~\ref{thm:VerbesserteQuant}]
    The refinement follows the argument in
    \cite[proof of Theorem~6.9]
    {dipierro2023quantitativestabilityoverdeterminednonlocal}.
    Set
    \[
        \varepsilon:=[u_\phi]_{\mathcal N_t},
        \qquad
        q:=\frac{1}{s+2},
        \qquad
        \theta:=\frac{1}{s+1+\alpha^{-1}}.
    \]
    Throughout the proof, constants depend only on the quantities
    listed in the statement.

    \medskip
    \noindent\textbf{Step 1. Normalization.}
    Let $z_0$ be the intersection of the critical hyperplanes
    associated with the coordinate directions, and set
    \[
        D:=\operatorname{diam}(\Omega),
        \qquad
        R:=\max_{x\in\overline\Omega}|x-z_0|.
    \]
    Each coordinate of $z_0$ lies between the corresponding
    coordinate extrema of $\Omega$. Hence
    \begin{equation}\label{eq:quant-scale-bounds}
        \frac D2\leq R\leq\sqrt n\,D.
    \end{equation}
    Define
    \[
        \begin{aligned}
            \widehat\Omega&:=R^{-1}(\Omega-z_0),
            &\widehat u(x)&:=u(z_0+Rx),\\
            \widehat\phi(z)&:=\phi(Rz),
            &\widehat t&:=t/R.
        \end{aligned}
    \]
    Then $\widehat\Omega\subset B_1(0)$, with
    $\max_{\partial\widehat\Omega}|x|=1$, and its critical
    coordinate hyperplanes pass through the origin. Moreover,
    $\widehat u$ solves the rescaled problem with
    $\widehat f=R^{2s}f$, and
    \[
        (\widehat\phi\ast\widehat u)(x)
        =R^{-n}(\phi\ast u)(z_0+Rx),
        \qquad
        \widehat\varepsilon
        :=[\widehat u_{\widehat\phi}]_{\mathcal N_{\widehat t}}
        =R^{1-n}\varepsilon.
    \]

    The rescaled separation distance, monotonicity constant,
    and interior ball radius are
    $\widehat d_0=d_0/R$,
    $\widehat m_0=Rm_0$, and
    $\mathfrak r_{\widehat\Omega}=\mathfrak r_\Omega/R$.
    The boundary charts have the form $R^{-1}\psi(R\,\cdot)$.
    Their radius may be chosen as
    $\widehat\rho=\min\{\rho/R,1/8\}$, and their
    $C^\alpha$ bounds are controlled by $M,\alpha,R,R^{-1}$.
    Thus their parameters remain controlled by the original
    data through \eqref{eq:quant-scale-bounds}.
    Also, $L_{\widehat f}=R^{2s}L_f$ and
    \[
        \|\widehat u\|_{L_s(\mathbb R^n)}
        =R^{-n}\int_\Omega
        \frac{u(y)}
        {1+|(y-z_0)/R|^{n+2s}}\,dy
        \geq \frac{1}{2R^n}\|u\|_{L_s(\mathbb R^n)}.
    \]
    The inequality uses $|(y-z_0)/R|\leq1$ on $\Omega$ and
    $\|u\|_{L_s(\mathbb R^n)}\leq\int_\Omega u$.
    Thus the reciprocal of the rescaled coefficient in
    \eqref{eq:UballEstimate2}, and all constants below,
    are controlled by the original data.

    Until the final rescaling, we omit the hats.

    \medskip
    \noindent\textbf{Step 2. Concentric inner and outer balls.}
    Since $\Omega\subset B_1(0)$,
    \[
        \bigl|\{x\in\Omega:d_{T_\star}(x)\leq\beta\}\bigr|
        \leq C(n)\beta
        \qquad\text{for every }\beta>0.
    \]
    Using this bound in the decomposition from the proof of
    Proposition~\ref{prop:VerbesserteQuantKontrolle1}, together
    with Lemma~\ref{lem:UdistNt} and
    \eqref{eq:UballEstimate2}, gives
    \[
        |\Omega\triangle\Omega^\star|
        \leq C\left(
        \frac{\varepsilon}{\gamma}
        +\beta
        +\left(\frac{\gamma}{\beta}\right)^{1/s}
        \right)
        \qquad\text{for }\beta,\gamma>0.
    \]
    Taking $\beta=\varepsilon^q$ and
    $\gamma=\beta^{s+1}$ yields
    $|\Omega\triangle\Omega^\star|\leq C\varepsilon^q$,
    uniformly in the moving-plane direction.
    For $\varepsilon=0$, the same conclusion follows by
    taking $\gamma=\beta^{s+1}$ and letting $\beta\downarrow0$.

    Applying \eqref{eq:quant-plane-control} therefore gives
    \[
        L:=\sup_{e\in\mathbb S^{n-1}}|\lambda_\star(e)|
        \leq C\varepsilon^q
    \]
    for sufficiently small $\varepsilon$.
    The required smallness depends only on the stated data,
    since $|\Omega|\geq|B_1|\mathfrak r_\Omega^n$.
    Choose $\varepsilon_0\in(0,1]$ sufficiently small that
    $\varepsilon\leq\varepsilon_0$ ensures $L\leq1/8$ and
    the measure condition in \eqref{eq:quant-plane-control}
    for both error bounds
    $\mathcal E=C\varepsilon^q$ and
    $\mathcal E=\widetilde C_*\varepsilon^q$.
    Here $\widetilde C_*$ is the constant in
    Proposition~\ref{prop:VerbesserteQuantKontrolle1}.
    If $\varepsilon>\varepsilon_0$, the desired estimate
    follows from
    $\rho(\Omega)\leq2\leq 2\varepsilon_0^{-\theta}\varepsilon^\theta$.
    We may therefore assume $\varepsilon\leq\varepsilon_0$.

    Fix $y\in\Omega$ and $x\notin\Omega$, and set
    \[
        e:=\frac{y-x}{|y-x|},
        \qquad
        h:=\frac{x+y}{2}\cdot e.
    \]
    Then $T_h$ is the perpendicular bisector of $[x,y]$.
    Moreover,
    \[
        y\cdot e-h=\frac{|y-x|}{2}>0,
        \qquad
        \sigma_h(y)
        =y-2(y\cdot e-h)e
        =x.
    \]
    Thus $y\in\Omega\cap H_h$, whereas
    $\sigma_h(y)\notin\Omega$.
    If $h>\lambda_\star(e)$, this would contradict the
    moving-plane inclusion $\Omega_H^h\subseteq\Omega$.
    Consequently,
    \[
        \frac{|y|^2-|x|^2}{2|y-x|}
        =\frac{x+y}{2}\cdot\frac{y-x}{|y-x|}
        =h
        \leq\lambda_\star(e)
        \leq L.
    \]
    If $0\notin\Omega$, taking $x=0$ and letting $|y|\to1$
    would give $L\geq1/2$. Hence $0\in\Omega$.
    Set
    \[
        r:=\min_{x\in\partial\Omega}|x|,
        \qquad
        \delta:=1-r.
    \]
    Taking a minimizing boundary point $x$ in the preceding
    inequality, using $|y-x|\leq|y|+r$, and letting $|y|\to1$
    gives
    \begin{equation}\label{eq:quant-centered-width}
        \delta\leq2L,
        \qquad
        B_r(0)\subseteq\Omega\subseteq B_1(0),
        \qquad
        r\geq\frac34.
    \end{equation}

    \medskip
    \noindent\textbf{Step 3. The improved exponent.}
    If $\delta=0$, there is nothing to prove.
    Otherwise, if \eqref{eq:radialCutoff} fails, then
    \[
        \delta
        <4^{\frac{\alpha(s+2)}{(\alpha-1)(s+1)}}
        \varepsilon^{\frac{\alpha}{(\alpha-1)(s+1)}}
        \leq C\varepsilon^\theta,
    \]
    because $\varepsilon\leq1$ and
    $\alpha/((\alpha-1)(s+1))>\theta$.

    If \eqref{eq:radialCutoff} holds,
    Proposition~\ref{prop:VerbesserteQuantKontrolle1} applies
    in every direction with $\rho_i=r$ and $\rho_e=1$.
    Since $\delta\leq1/4$, its bound is at most
    $\widetilde C_*\varepsilon^q$, so our choice of
    $\varepsilon_0$ permits \eqref{eq:quant-plane-control}.
    Applying it to the improved bound and using
    \eqref{eq:quant-centered-width} gives
    \[
        \delta
        \leq2L
        \leq C
        \delta^{\frac{\alpha-1}{\alpha(s+2)}}
        \varepsilon^{\frac{1}{s+2}}.
    \]
    Dividing by the power of $\delta$ and raising to the
    corresponding reciprocal exponent gives
    \[
        \rho(\Omega)\leq\delta
        \leq C\varepsilon^{\frac{1}{s+1+\alpha^{-1}}}
        =C\varepsilon^\theta.
    \]

    Restoring the original notation and scale, we conclude that
    \[
        \rho(\Omega)
        =R\,\rho(\widehat\Omega)
        \leq CR\,\widehat\varepsilon^\theta
        =CR^{1+(1-n)\theta}\varepsilon^\theta
        \leq\widetilde C\,\varepsilon^\theta,
    \]
    where the last inequality follows from
    \eqref{eq:quant-scale-bounds}.
\end{proof}

\section{Appendix}

\subsection{A counterexample for the outer normal map}
\label{app:tangential-counterexample}

\begin{proposition}\label{prop:tangential-counterexample}
    For every $n\geq3$ and $t>0$, there exists a bounded $C^{1,1}$
    domain $\Omega\subset\mathbb{R}^n$ such that
    $\lambda_\star=0$ in the direction $e_1$,
    $0\in\partial\Omega$, and $\nu(0)=e_n$.
    Thus, $e_1\in T_0\partial\Omega\cap T_0\partial\Omega^\star$.
    Nevertheless, there are no sequences $p_k\in\partial\Omega$ with
    $p_k\to0$ and $b_k>0$ such that
    \[
        \frac{N_t(p_k,\nu(p_k))-t e_n}{b_k}\longrightarrow e_1.
    \]
\end{proposition}

\begin{proof}
    Write $x=(y,w)\in\mathbb{R}^{n-1}\times\mathbb{R}$ and set
    $\psi(y):=(y_1+y_2)|y|$.
    Choose $\chi\in C^\infty(\mathbb{R},[0,1])$ with
    $\chi=0$ on $(-\infty,-1/4]$ and $\chi=1$ on $[-1/8,\infty)$.
    Define
    \[
        Q(y,w):=w^2+w+|y|^4+\frac{2}{t}\chi(w)\psi(y),
    \]
    and let $\Omega$ be the component of $\{Q<0\}$ containing
    $-e_n/2$.

    Since $\psi\in C^{1,1}$ and $|\psi(y)|\leq\sqrt2|y|^2$,
    the function $Q$ is coercive and locally $C^{1,1}$.
    For $r:=|y|>0$,
    \[
        \nabla\psi(y)
        =r(e_1+e_2)+\frac{y_1+y_2}{r}\,y.
    \]
    Thus, $\nabla_yQ=0$ forces $\chi(w)>0$ and
    \[
        y=-\frac{r}{\sqrt2}(e_1+e_2),
        \qquad
        r^2=\frac{\sqrt2}{t}\chi(w).
    \]
    If also $Q=0$, then
    \[
        w(w+1)=\frac{2}{t^2}\chi(w)^2>0.
    \]
    Since $\chi(w)>0$ implies $w>-1/4$, we obtain $w>0$.
    Consequently, $\chi(w)=1$, $\chi'(w)=0$, and
    $\partial_wQ=2w+1>0$.
    At $y=0$, the only zeros have $w=0,-1$, where
    $\partial_wQ=\pm1$.
    The implicit function theorem therefore gives a $C^{1,1}$
    boundary for $\Omega$.
    Moreover, $Q(0,w)=w(w+1)<0$ for $-1<w<0$, so
    $0\in\partial\Omega$ and $\nu(0)=e_n$.

    For $y\neq0$,
    \[
        \partial_1\psi(y)
        =\frac{2y_1^2+y_1y_2+\sum_{j=2}^{n-1}y_j^2}{|y|}
        >0.
    \]
    Let $\lambda\geq0$ and $p=(y,w)\in\Omega\cap H_\lambda$.
    Along $[p,\sigma_\lambda(p)]$, the first coordinate decreases
    and its absolute value stays at most $y_1$.
    Thus $|y|^4$ and, by $\partial_1\psi\geq0$, $\psi(y)$
    never exceed their initial values.
    Hence $Q\leq Q(p)<0$ on the segment.
    The segment stays in the same component of $\{Q<0\}$, giving
    $\Omega_H^\lambda\subseteq\Omega$.
    On the other hand,
    \[
        \Omega\cap\{w=-1/2\}
        =\{(y,-1/2):|y|<1/\sqrt2\}.
    \]
    For every $\lambda<0$, reflection sends points of this slice
    sufficiently close to $(e_1/\sqrt2,-1/2)$ outside the slice.
    Thus, $\lambda_\star=0$.

    Near $0$, write $\partial\Omega$ as $p(y)=(y,g(y))$, with
    $g(0)=0$ and $\Omega$ below the graph.
    Since $\chi(g(y))=1$ for small $y$, we have
    \[
        g(y)^2+g(y)+r^4+\frac{2}{t}\psi(y)=0.
    \]
    This gives $g(y)=O(r^2)$, and differentiation yields
    \[
        \nabla g(y)
        =-\frac{4r^2y+(2/t)\nabla\psi(y)}{1+2g(y)}
        =-\frac{2}{t}\nabla\psi(y)+O(r^3).
    \]
    The outer normal is
    \[
        \nu(p(y))
        =\frac{(-\nabla g(y),1)}{\sqrt{1+|\nabla g(y)|^2}}.
    \]
    Hence the first $n-1$ components of
    $N_t(p(y),\nu(p(y)))-t e_n$ are
    \[
        Z(y):=y-t\frac{\nabla g(y)}{\sqrt{1+|\nabla g(y)|^2}}
        =y+2\nabla\psi(y)+O(r^3).
    \]
    For $\omega:=y/r\in\mathbb{S}^{n-2}$, it follows that
    \[
        \begin{aligned}
            \frac{Z_2(y)}{r}
            &=\omega_2+2(1+\omega_1\omega_2+\omega_2^2)+O(r^2)\\
            &\geq1+\omega_2+2\omega_2^2+O(r^2)
            \geq\frac78+O(r^2),
        \end{aligned}
    \]
    where we used $2\omega_1\omega_2\geq-1$.
    All remainders are uniform in $\omega$.
    Since also $|Z_1(y)|=O(r)$, there exist $c,C>0$ such that,
    for all sufficiently small $y$,
    \[
        Z_2(y)\geq c|y|,
        \qquad
        |Z_1(y)|\leq C|y|,
        \qquad
        Z_2(y)\geq\frac{c}{C}|Z_1(y)|.
    \]
    For any proposed sequences, write $p_k=p(y_k)$ with $y_k\to0$.
    Dividing the last inequality by $b_k>0$ and passing to the limit
    would give $0\geq c/C>0$, a contradiction.
\end{proof}

\section*{Acknowledgments}
I thank Julian Scheuer for proposing the problem and for checking
some of the mechanisms underlying the proofs of
Proposition~\ref{prop:VerlängerungDesTubes} and
Theorem~\ref{thm:Berglemma}.
I am also grateful to Tobias Weth for checking the key idea in
Part~II of the proof of Theorem~\ref{thm:Berglemma}, particularly
the geometric intuition behind Step~\ref{step:exclusion}.
I thank Deniz Hamdy and Luca Iffland for discussions on the proof
of Theorem~\ref{thm:Berglemma}.

\section*{AI Declaration}

I used ChatGPT (OpenAI, GPT-6 Astra) to revise the
language throughout the manuscript. ChatGPT also generated the example in the appendix. 

\section*{Statements and Declarations}

\noindent\textit{Data availability.} No datasets were generated or analysed in this study.

\noindent\textit{Funding.} The author received no specific funding for this work.

\noindent\textit{Competing interests.} The author has no relevant financial or non-financial interests to disclose.



\bibliographystyle{amsplain}
\bibliography{literatur}

\end{document}